\documentclass[11pt,a4paper,reqno]{amsart}

\usepackage[T1]{fontenc}
\usepackage{lmodern}
\usepackage{microtype}
\usepackage{amsmath,amssymb,amsfonts,amsthm}
\usepackage{indentfirst,graphicx,booktabs,enumerate}
\usepackage{tikz}
\usepackage[hidelinks]{hyperref}

\makeatletter
\let\paper@setaddresses\@setaddresses
\renewcommand{\@setaddresses}{%
  \begingroup\raggedright\setlength{\parskip}{0pt}%
  \paper@setaddresses\endgroup}
\makeatother

\newtheorem{theorem}{Theorem}[section]

\newtheorem{corollary}[theorem]{Corollary}
\newtheorem{lemma}[theorem]{Lemma}
\newtheorem{conjecture}{Conjecture}
\numberwithin{equation}{section}
\newcommand{\dd}{\,\mathrm{d}}
\allowdisplaybreaks[1]
\title[Critical periods of quintic Hamiltonians]
{Critical periods of hyperelliptic Hamiltonians of degree five
with two nonreal critical points}
\author[H. Liu]{Hongpu Liu}
\address{School of Mathematics (Zhuhai), Sun Yat-sen University,
Zhuhai 519082, China}
\email[Hongpu Liu]{liuhp28@mail2.sysu.edu.cn}
\author[T. Long]{Teng Long}
\address{School of Mathematics and Computational Science,
Xiangtan University, \mbox{Xiangtan 411105, China}}
\email[Teng Long]{longteng@xtu.edu.cn}
\author[Z. Zhuang]{Ziwei Zhuang}
\address{School of Mathematics and System Science, Guangdong Polytechnic Normal University,
\mbox{Guangzhou, 510665, P. R. China}}
\email[Ziwei Zhuang]{zhuangzw@gpnu.edu.cn}
\date{}
\hypersetup{
 pdftitle={Critical periods of hyperelliptic Hamiltonians of degree five with two nonreal critical points},
 pdfauthor={Hongpu Liu, Teng Long, Ziwei Zhuang}
}

\begin{document}
\begin{abstract}
We study the monotonicity and the number of critical periods
of the period function of hyperelliptic Hamiltonian systems
of the form $H(x,y)=y^2/2+P(x)$, where $P$ is a real
polynomial of degree five.
For the case in which all the zeros of $P'$ are real,
Li and Lu (2008) proved that the period function has at
most one critical period on each period annulus.
A shorter and purely analytic proof of this result was
given by Yang and Zeng (2009) as an application of their
general results on potential systems with polynomial
restoring forces having only real zeros.
In this paper, we consider the case in which $P'$ has
two distinct real zeros and a pair of nonreal conjugate
zeros. We prove that the period function has at most
two critical periods, counted with multiplicity, on the
entire period annulus and that this upper bound is sharp.
Consequently, the maximum number of critical periods on
a single period annulus of a hyperelliptic Hamiltonian
system of degree five is two.
\end{abstract}

\maketitle

\section{Introduction and main results}\label{sec:1}
We consider the Hamiltonian system
\begin{equation}\label{eq:system}
 \dot x=y,\qquad \dot y=-P'(x),
\end{equation}
with Hamiltonian
\[
 H(x,y)=\frac{y^2}{2}+P(x),
\]
where $P$ is a real polynomial of degree five.

A \emph{period annulus} is a maximal open annular region
in the phase plane foliated by periodic orbits.
On each period annulus, the periodic orbits can be
parametrized by their energy $h$.
The function $T(h)$ assigning to each periodic orbit
its minimal period is called the \emph{period function}.
A zero of $T'(h)$ of multiplicity $m$ corresponds to a
\emph{critical period} of multiplicity $m$.

The qualitative properties of the period function have
received considerable attention, particularly for potential
systems. Among the most extensively studied problems are
the monotonicity of the period function and the bifurcation
of critical periods. Classical criteria for monotonicity
were established by Schaaf~\cite{Schaaf1985} and
Chicone~\cite{Chicone1987}.
More generally, criteria for bounding the number of
critical periods were developed by Ma\~nosas and
Villadelprat~\cite{MV2009} and Garijo and
Villadelprat~\cite{GV2014}.

For polynomial potential systems, a natural question is
how the number of critical periods on a single period
annulus depends on the degree of the potential.
In this paper, we address this question for quintic
potentials.

The local version of this problem was studied by
Chicone and Jacobs~\cite[Theorem~4.4]{ChiconeJacobs1989},
who proved that at most two critical periods can
bifurcate from a nondegenerate center of a quintic
potential system and that this bound is sharp.
It is then natural to ask whether the same upper bound
holds on the entire period annulus.

An important step towards answering this question was
taken by Li and Lu~\cite{LiLu2008}, who considered
system~\eqref{eq:system} under the assumption that all
the zeros of $P'$ are real.
They proved that the period function has at most one
critical point on each period annulus.
More precisely, the period function is monotone if
the periodic orbits surround a single nondegenerate
equilibrium and has exactly one simple critical point
if the enclosed equilibria have total multiplicity three.
Subsequently, Yang and Zeng~\cite{YangZeng2009} studied
potential systems with polynomial restoring forces of
arbitrary degree having only real zeros.
As an application of their general results, they gave
a shorter, purely analytic proof of the theorem of
Li and Lu.

It remains to consider the case in which $P'$ has
a pair of nonreal conjugate zeros.
Since the existence of a period annulus requires
a local minimum of $P$, the polynomial $P'$ must
have a real zero of odd multiplicity.
Consequently, its two remaining zeros are real and
distinct, corresponding to a nondegenerate center
and a hyperbolic saddle.
For this configuration, Li formulated the following
conjecture in his survey on period functions.

\begin{conjecture}[\cite{Li2023}]\label{conj:Li}
If $P'$ has two distinct real zeros and a pair of
nonreal conjugate zeros, then the period function
of system~\eqref{eq:system} has at most two critical
periods on the entire period annulus.
\end{conjecture}

The existence of two critical periods is closely
related to the problem of obtaining lower bounds
for the number of critical periods of polynomial
systems.
Cima, Gasull and da Silva~\cite{CGS2008} obtained
such bounds by perturbing a linear center.
A different construction was given by
Cen~\cite[Theorem~2.7]{Cen2021}, based on perturbations
of systems with degenerate equilibria.
In the quintic case, this construction consists in
splitting a double real zero of $P'$ into a pair of
nonreal conjugate zeros and yields at least two
critical periods on a single period annulus.
More recently, Wang~\cite[Example~5.4]{Wang2022}
exhibited a quintic potential system with exactly
two critical periods.
Thus, the value two in Conjecture~\ref{conj:Li}
is attained. The question is whether it can be exceeded.

In this paper, we prove that the upper bound in
Conjecture~\ref{conj:Li} holds even when the critical
periods are counted with multiplicity.
We also identify an open set of parameters for which
two simple critical periods occur.
Together with the results of Li and Lu~\cite{LiLu2008}
and Yang and Zeng~\cite{YangZeng2009} for the case
in which all the zeros of $P'$ are real, this gives
the following conclusion.
The maximum number of critical periods, counted with
multiplicity, on a single period annulus of a quintic
potential system is two.

In addition, we determine the regions in the parameter
plane where the period function is monotone and describe
the bifurcation curves of critical periods.

\subsection{Normal form and sharp bound}
We follow the normalization of
Gavrilov and Iliev~\cite[Section~3]{GI2004}. If $s_0$ and $c$ are
the abscissas of the saddle and the center, respectively, write
\[
 P'(x)=a(x-s_0)(x-c)\big((x-u)^2+v^2\big),\qquad v>0.
\]
Let $d=c-s_0$. Since $P''(c)=ad((c-u)^2+v^2)>0$, we have
$ad>0$ and hence $\lambda=ad^3>0$. With
\[
 x=s_0+d\xi,\qquad y=d\sqrt{\lambda}\,\eta,\qquad
 \tau=\sqrt{\lambda}\,t,
\]
the saddle moves to $(0,0)$ and the center to $(1,0)$.
Renaming the variables gives
\begin{equation}\label{eq:1.1}
 \dot x=y,\qquad \dot y=-f(x),\qquad
 f(x)=x(x-1)\big((x-\alpha)^2+\beta^2\big),
\end{equation}
where $\alpha=(u-s_0)/d$ and $\beta=v/d\ne0$. We use
\[
 V(x)=\int_1^x f(z)\dd z,\qquad
 H(x,y)=y^2/2+V(x),\qquad h_s=V(0).
\]
For $0<h<h_s$, let $\gamma_h$ denote the oval of $H=h$ around
$(1,0)$ and let $T(h)$ be its minimal period. The original
energy and period are $P(c)+\lambda d^2h$ and $T(h)/\sqrt\lambda$,
so this normalization preserves the critical periods and their
multiplicities.

\begin{theorem}[Sharp bound]\label{thm:1.1}
On the full interval $0<h<h_s$, the period derivative $T'$ of
system~\eqref{eq:1.1} has at most two zeros, counted with
multiplicity. If there are two distinct zeros, both are
simple and correspond, in order of increasing energy, to a
local maximum and a local minimum of $T$. If $h_*$ is a
double zero of $T'$, then $T'''(h_*)>0$.

For each fixed $0<\alpha<5/2$ with $\alpha\ne1$, there are
exactly two simple critical periods for all sufficiently small
$|\beta|>0$.
\end{theorem}

Together with the results of Li and Lu~\cite{LiLu2008} and
Yang and Zeng~\cite{YangZeng2009} for the case in which all
zeros of $P'$ are real, Theorem~\ref{thm:1.1} covers every
quintic potential admitting a period annulus. The sharp bound
on a single annulus is therefore two.

\smallskip\noindent\textit{Idea of the proof.}
Since $T'$ can change sign twice, we look for a positive
weight $D$ such that $(D T')'$ has at most one zero.
Rolle's theorem then gives the desired bound, provided that
any zero of $(D T')'$ is simple.

To find $D$, we compare the values of $(V/f^2)'$ at the two
turning points of each oval. Such comparisons are central to
criteria for monotonicity and bounds on critical
periods~\cite{GV2014,MV2009,VZ2020} and for the Chebyshev
property of Abelian integrals~\cite{GMV2011}. For earlier
criteria, see~\cite{Chicone1987,ChowSanders1986,ChowWang1986,Schaaf1985}.
Here the two nonreal zeros of $f$ suggest the weight
\[
 D(h)=\big|h-V(\alpha+i\beta)\big|^2 .
\]
Indeed, $D(V)$ cancels the poles of $V/f^2$ at $\alpha\pm i\beta$.
We show that $D>0$ on $[0,h_s]$ and express $(D T')'$ as a
single Abelian integral. A splitting argument of Liu and
Xiao~\cite{LX2020} reduces the zero count for this integral to
the sign condition in Lemma~\ref{lem:3.2}. It also shows that
any stationary point of $D T'$ is a nondegenerate minimum.
Appendix~\ref{app:comparison} proves the sign condition by a
comparison at equal potential values and a finite verification
of polynomial inequalities in exact arithmetic.

\subsection{Monotonicity and bifurcations at the center}
A simple critical period persists under small parameter changes.
For $\beta\ne0$, the derivative $T'$ is positive near the saddle,
uniformly on compact parameter sets. Thus the number of critical
periods can change in only two ways. A zero of $T'$ can reach
the center, or two zeros can coalesce in the interior of the
annulus. We study these mechanisms separately, as
in~\cite{MRV2017}.

A zero can reach the center only if $T'(0)=0$.
By~\eqref{eq:2.4}, the first period constant $T'(0)$ has the sign of
\[
 \Delta=10\beta^4+(20\alpha^2-62\alpha+33)\beta^2
          +(1-\alpha)^2(10\alpha^2-42\alpha+63).
\]

As a quadratic in $\beta^2$, $\Delta$ has discriminant
$9(3-2\alpha)(62\alpha-53)$. For $53/62\le\alpha\le3/2$, let
$\beta_-\le\beta_+$ be the nonnegative numbers defined by
\begin{equation}\label{eq:1.2}
 \beta_\pm^2=
 \frac{-20\alpha^2+62\alpha-33\ \pm3\sqrt{(3-2\alpha)(62\alpha-53)}}{20}.
\end{equation}
Let $\rho$ be the unique real root of
$20\rho^3-30\rho^2+27\rho-27=0$, and set
\[
 \alpha_0=1-\frac{\rho-1}{2(1-\rho+10\rho^2/9)}
          \approx0.910707.
\]
On the upper branch $|\beta|=\beta_+(\alpha)$ of
\eqref{eq:1.2}, the sign of $T''(0)$ changes at $\alpha_0$.

\begin{theorem}[Monotonicity and simple critical periods]\label{thm:1.2}
Let $\beta\ne0$. The following assertions hold for
system~\eqref{eq:1.1}.
\begin{enumerate}[(i)]
\item If $\alpha\le0$ or $\alpha\ge5/2$, then $T'(h)>0$ on
$(0,h_s)$. The same conclusion holds if $3/2<\alpha<5/2$
and $(\alpha-2)^2+\beta^2\ge1$.
\item There is exactly one simple critical period if and only if
the parameters satisfy one of the following two conditions.
\[
 \begin{array}{ll}
 53/62\le\alpha<\alpha_0,&\beta_-\le|\beta|\le\beta_+,\quad\text{or}\\[2pt]
 \alpha_0\le\alpha\le3/2,&\beta_-\le|\beta|<\beta_+ .
 \end{array}
\]
This critical period is a minimum of $T$.
\item If $53/62\le\alpha\le3/2$ and $0<|\beta|<\beta_-$, then
there are exactly two simple critical periods.
\item If $\alpha_0\le\alpha\le3/2$ and $|\beta|\ge\beta_+$,
then $T'(h)>0$ on $(0,h_s)$. If $0<\alpha<\alpha_0$ or
$3/2<\alpha<5/2$, the same holds for $|\beta|\ge\sqrt3/2$.
\end{enumerate}
\end{theorem}

The center can give rise to either one or two critical periods.
Two vertical sections of Figure~\ref{fig:1} illustrate the
difference. For $\alpha=1$ we have $\beta_-=0$ and
$\beta_+=3/\sqrt{10}$. There is a single minimum for
$0<\beta^2<9/10$, and $T'>0$ for $\beta^2\ge9/10$. For
$\alpha=3/2$, the two roots coincide at $\sqrt3/2$. There are
two simple critical periods for $0<\beta^2<3/4$ and none for
$\beta^2\ge3/4$. The choice $(\alpha,\beta)=(3/2,1/2)$ recovers
Wang's example~\cite{Wang2022}.

\subsection{Double critical periods in the interior}
Two simple zeros of $T'$ can also merge at a positive energy.
The corresponding parameters separate regions with two simple
critical periods from regions with none. Since
the system is unchanged when $\beta$ is replaced by $-\beta$,
we work in the upper half-plane. Let
\[
 P=(\alpha_0,\beta_+(\alpha_0)),\qquad Q=(3/2,\sqrt3/2).
\]

\begin{theorem}[Bifurcation curves]\label{thm:1.3}
In the half-plane $\beta>0$, the parameters for which
system~\eqref{eq:1.1} has a double critical period form two
disjoint simple analytic arcs, with all four endpoints excluded.
\begin{enumerate}[(i)]
\item The first arc joins $(0,0)$ to $P$ and is tangent to
$\Delta=0$ at $P$. Near $(0,0)$ it satisfies
$\beta=k_0\alpha+O(\alpha^2)$ for some $k_0>0$.
\item The second arc joins $Q$ to $(5/2,0)$ and is tangent to
$\Delta=0$ at $Q$. Near $(5/2,0)$ it satisfies
$\alpha=5/2-8\beta^2/5+O(\beta^3)$.
\end{enumerate}
On one side of each arc, $T'(h)>0$ throughout the annulus.
On the other side, there are exactly two simple critical periods.
\end{theorem}

\begin{figure}[!htbp]
 \centering
\resizebox{.96\linewidth}{!}{%
\begin{tikzpicture}[x=1bp,y=1bp,inner sep=1pt,line join=round,
                    line cap=round,font=\normalsize]
 \definecolor{axisink}{HTML}{182D3C}
 \definecolor{oneperiod}{HTML}{13598B}
 \definecolor{twoperiods}{HTML}{893D15}
 \definecolor{noperiod}{HTML}{086149}
 \definecolor{doubleperiod}{HTML}{B22736}
 \definecolor{singlefill}{HTML}{DEEDF6}
 \definecolor{pairfill}{HTML}{FBEBDA}
 \def\lowercurve{%
    (167.29,81.25) (165.85,78.83) (164.24,75.72) (162.88,72.61) (161.72,69.42)
    (160.76,66.15) (160.01,62.81) (159.47,59.40) (159.15,55.93) (159.04,52.42)
    (159.15,48.87) (159.48,45.16) (160.05,41.43) (160.84,37.69) (161.90,33.81)
    (163.18,29.93) (164.74,25.93) (166.52,21.95) (168.60,17.88) (170.96,13.71)
    (173.63,9.48) (176.67,5.06) (180.02,0.59) (180.48,0.00) (184.33,4.70)
    (188.59,9.55) (193.44,14.72) (198.97,20.28) (205.57,26.59) (214.73,35.02)
    (228.68,47.85) (234.33,53.38) (238.67,57.91) (242.21,61.93) (245.11,65.55)
    (247.48,68.86) (249.44,71.95) (251.00,74.84) (252.24,77.59) (253.18,80.21)
    (253.83,82.70) (254.21,85.05) (254.35,87.28) (254.35,87.49)}
 \def\uppercurve{%
    (167.29,81.25) (169.25,84.15) (171.39,86.93) (173.78,89.66) (176.34,92.25)
    (179.06,94.68) (182.01,97.01) (185.09,99.17) (188.30,101.15) (191.70,102.99)
    (195.20,104.63) (198.86,106.10) (202.58,107.34) (206.32,108.37) (210.06,109.16)
    (213.89,109.75) (217.67,110.11) (221.38,110.23) (224.99,110.12) (228.39,109.80)
    (231.66,109.28) (234.77,108.55) (237.62,107.67) (240.30,106.61) (242.71,105.42)
    (244.92,104.08) (246.86,102.64) (248.60,101.08) (250.08,99.46) (251.34,97.73)
    (252.36,95.97) (253.18,94.12) (253.78,92.19) (254.17,90.19) (254.34,88.12)
    (254.35,87.49)}
 \def\leftarc{%
    (167.29,81.25) (163.50,75.44) (159.79,70.15) (156.23,65.45) (152.41,60.80)
    (148.77,56.72) (144.98,52.81) (141.34,49.34) (136.60,45.18) (132.49,41.86)
    (127.24,37.94) (120.42,33.28) (112.61,28.40) (106.61,24.95) (100.93,21.91)
    (95.54,19.25) (90.36,16.90) (84.41,14.47) (77.86,12.06) (70.97,9.80)
    (63.43,7.56) (54.41,5.13) (43.95,2.54) (32.75,0.00)}
 \def\rightarc{%
    (254.35,87.49) (254.45,84.79) (254.76,82.17) (255.28,79.70) (256.00,77.35)
    (256.95,75.04) (258.10,72.87) (259.38,70.91) (260.96,68.89) (262.90,66.82)
    (264.82,65.08) (267.01,63.34) (269.51,61.61) (272.89,59.56) (276.69,57.56)
    (280.89,55.61) (285.46,53.73) (291.20,51.60) (298.23,49.26) (306.62,46.70)
    (318.44,43.34) (348.92,34.82) (358.74,31.79) (366.47,29.17) (372.05,27.11)
    (378.36,24.50) (383.36,22.15) (387.31,20.02) (390.42,18.10) (392.86,16.36)
    (395.20,14.42) (396.93,12.71) (398.43,10.92) (399.63,9.15) (400.59,7.29)
    (401.27,5.53) (401.75,3.60) (402.02,1.60) (402.08,0.00)}
 \foreach \ys in {1,-1}{
  \begin{scope}[yscale=\ys]
   \fill[pairfill] plot coordinates {\leftarc}
     -- (402.08,0) -- plot coordinates {%
    (402.08,0.00) (402.02,1.60) (401.75,3.60) (401.27,5.53) (400.59,7.29)
    (399.63,9.15) (398.43,10.92) (396.93,12.71) (395.20,14.42) (392.86,16.36)
    (390.42,18.10) (387.31,20.02) (383.36,22.15) (378.36,24.50) (372.05,27.11)
    (366.47,29.17) (358.74,31.79) (348.92,34.82) (318.44,43.34) (306.62,46.70)
    (298.23,49.26) (291.20,51.60) (285.46,53.73) (280.89,55.61) (276.69,57.56)
    (272.89,59.56) (269.51,61.61) (267.01,63.34) (264.82,65.08) (262.90,66.82)
    (260.96,68.89) (259.38,70.91) (258.10,72.87) (256.95,75.04) (256.00,77.35)
    (255.28,79.70) (254.76,82.17) (254.45,84.79) (254.35,87.49) (254.34,88.12)
    (254.17,90.19) (253.78,92.19) (253.18,94.12) (252.36,95.97) (251.34,97.73)
    (250.08,99.46) (248.60,101.08) (246.86,102.64) (244.92,104.08) (242.71,105.42)
    (240.30,106.61) (237.62,107.67) (234.77,108.55) (231.66,109.28) (228.39,109.80)
    (224.99,110.12) (221.38,110.23) (217.67,110.11) (213.89,109.75) (210.06,109.16)
    (206.32,108.37) (202.58,107.34) (198.86,106.10) (195.20,104.63) (191.70,102.99)
    (188.30,101.15) (185.09,99.17) (182.01,97.01) (179.06,94.68) (176.34,92.25)
    (173.78,89.66) (171.39,86.93) (169.25,84.15) (167.29,81.25)} -- cycle;
   \fill[singlefill] plot coordinates {\lowercurve}
     -- plot coordinates {%
    (254.35,87.49) (254.34,88.12) (254.17,90.19) (253.78,92.19) (253.18,94.12)
    (252.36,95.97) (251.34,97.73) (250.08,99.46) (248.60,101.08) (246.86,102.64)
    (244.92,104.08) (242.71,105.42) (240.30,106.61) (237.62,107.67) (234.77,108.55)
    (231.66,109.28) (228.39,109.80) (224.99,110.12) (221.38,110.23) (217.67,110.11)
    (213.89,109.75) (210.06,109.16) (206.32,108.37) (202.58,107.34) (198.86,106.10)
    (195.20,104.63) (191.70,102.99) (188.30,101.15) (185.09,99.17) (182.01,97.01)
    (179.06,94.68) (176.34,92.25) (173.78,89.66) (171.39,86.93) (169.25,84.15)
    (167.29,81.25)} -- cycle;
   \draw[oneperiod,line width=1.03bp] plot coordinates {\lowercurve};
   \draw[noperiod,line width=1.24bp] plot coordinates {\uppercurve};
   \draw[doubleperiod,line width=1.13bp,dash pattern=on 4.52bp off 2.37bp,
      line cap=butt] plot coordinates {\leftarc};
   \draw[doubleperiod,line width=1.13bp,dash pattern=on 4.52bp off 2.37bp,
      line cap=butt] plot coordinates {\rightarc};
   \foreach \pt in {(167.29,81.25),(254.35,87.49)}
     \filldraw[fill=noperiod,draw=white,line width=.6bp] \pt circle (2.3bp);
   \node[noperiod] at (96.28,82.54) {$0$};
   \node[noperiod] at (371.06,76.48) {$0$};
   \node[oneperiod] at (205.33,73.23) {$1$};
   \node[twoperiods] at (127.32,18.68) {$2$};
   \node[twoperiods] at (292.78,25.45) {$2$};
  \end{scope}
 }
 \begin{scope}[color=axisink]
  \draw[->,>=stealth,line width=.7bp]
  (12.07,0) -- (434.58,0);
\draw[->,>=stealth,line width=.7bp]
  (32.75,-120.73) -- (32.75,121.84);
  \foreach \pos/\lab in {106.62/{1/2},180.48/1,254.35/{3/2},328.21/2,402.08/{5/2}}{
    \draw[line width=.75bp] (\pos,0) -- (\pos,-2.63);
    \node[fill=white,font=\small] at (\pos,-9.5) {$\lab$};
  }
  \foreach \pos/\lab in {101.03/1,-101.03/{-1}}{
   \draw[line width=.75bp] (29.06,\pos) -- (32.75,\pos);
   \node[anchor=east,font=\small] at (27,\pos) {$\lab$};
  }
  \node at (158.9,94.9) {$P$};
  \node at (262.4,100.7) {$Q$};
  \node at (158.6,-93.0) {$P^*$};
  \node at (262.2,-101.4) {$Q^*$};
  \node at (25.5,118) {$\beta$};
  \node at (443.2,-3) {$\alpha$};
  \node[font=\small] at (24.9,-7.7) {$0$};
 \end{scope}
\end{tikzpicture}%
}
 \caption{Bifurcation diagram for \eqref{eq:1.1}. The numbers
 count simple critical periods. On the solid blue curves there
 is one nondegenerate minimum. The dark green curves, including their
 marked endpoints, have no critical periods. Each dashed red
 arc corresponds to one double critical period. The horizontal
 axis is excluded.}\label{fig:1}
\end{figure}
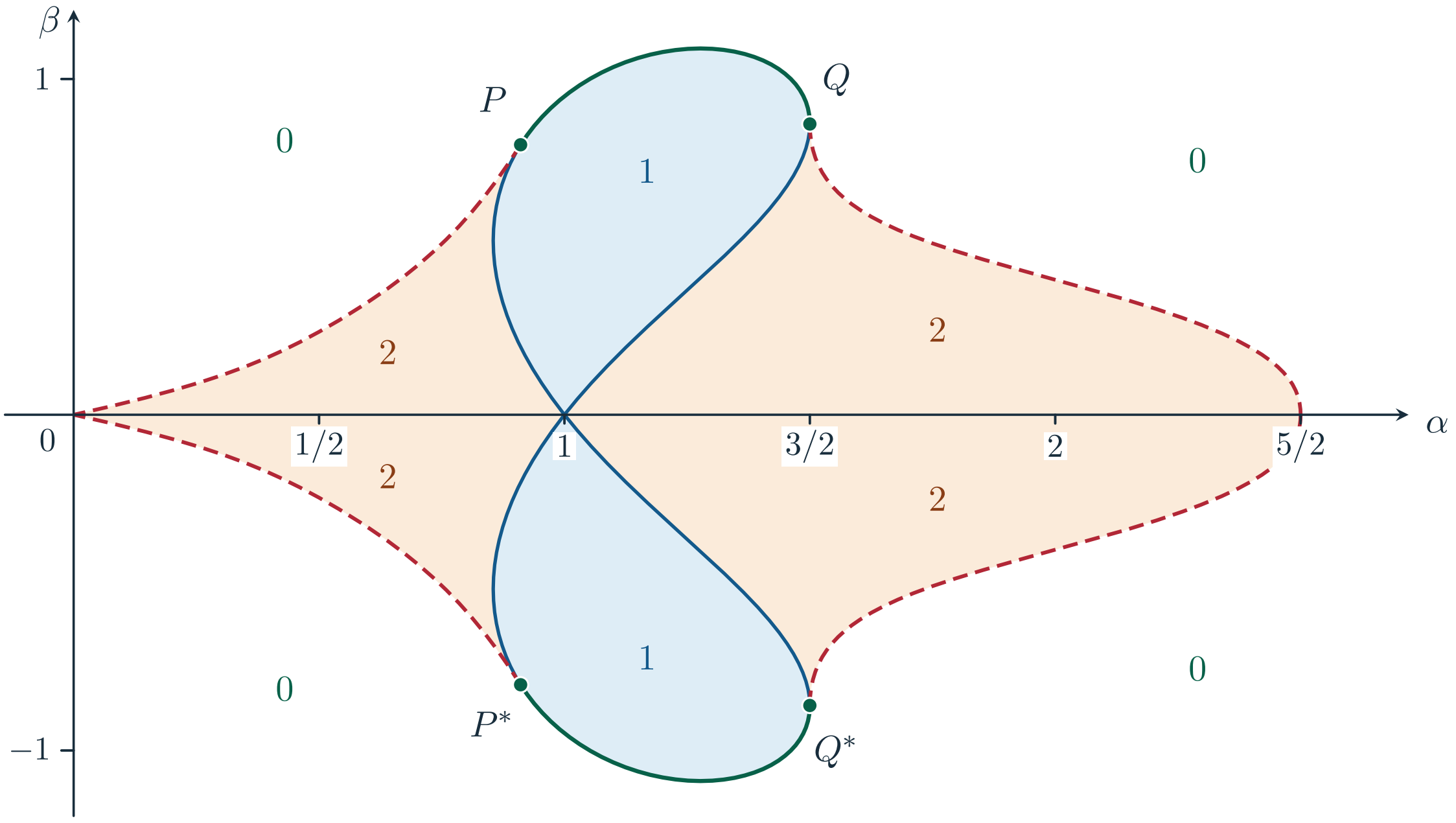

The solid curves in Figure~\ref{fig:1} are given by
\eqref{eq:1.2}. The points $P^*$ and $Q^*$ are the reflections
of $P$ and $Q$ across the horizontal axis. We drew the dashed
arcs by numerical continuation of $T'(h)=T''(h)=0$.
Theorem~\ref{thm:1.3} establishes their endpoints and
connections. Whether every vertical line meets each upper arc
at most once remains open.

\begin{samepage}
\smallskip\noindent\textit{Organization of the paper.}
Section~\ref{sec:2} gives the integral formulas and endpoint
estimates. Section~\ref{sec:3} proves the sharp bound and
derives a counting criterion. We apply it in
Section~\ref{sec:4} to prove Theorem~\ref{thm:1.2}.
Section~\ref{sec:5} establishes the local and global properties
of the arcs in Theorem~\ref{thm:1.3}.\par
\end{samepage}

\section{Period integrals and endpoint behavior}\label{sec:2}
We express the period and its derivative in terms of the distance
between the turning points. The resulting integral formulas give
two criteria, one for counting zeros and one for detecting a
decrease of the period. We then determine the sign of $T'$ near
each boundary of the annulus.

\subsection{Turning points and the involution}\label{sec:turning}
\begin{figure}[htbp]
 \centering
\resizebox{.96\linewidth}{!}{%
\begin{tikzpicture}[x=1bp,y=1bp,inner sep=1pt,line join=round,line cap=round]
 \definecolor{axisink}{HTML}{17212A}
 \definecolor{ovalink}{HTML}{124F76}
\draw[axisink,->,>=stealth,line width=.58bp]
  (3.19,0) -- (434.61,0);
\draw[axisink,->,>=stealth,line width=.58bp]
  (66.40,-77.50) -- (66.40,78.90);
 \foreach \ys in {1,-1}{
  \begin{scope}[yscale=\ys]
   \draw[axisink,line width=1bp] plot coordinates {%
    (4.89,84.68) (11.25,74.13) (17.57,64.06) (23.81,54.54) (30.04,45.42)
    (36.21,36.80) (42.36,28.59) (48.45,20.82) (54.50,13.46) (60.53,6.48)
    (66.40,0.00) (72.34,6.23) (78.27,12.11) (84.12,17.63) (89.96,22.83)
    (95.80,27.75) (101.69,32.41) (107.48,36.72) (113.34,40.82) (119.20,44.65)
    (125.01,48.18) (131.05,51.60) (136.97,54.68) (143.06,57.62) (148.96,60.21)
    (155.00,62.64) (161.18,64.88) (167.47,66.93) (173.88,68.77) (180.39,70.42)
    (186.99,71.86) (193.66,73.09) (200.82,74.18) (208.04,75.04) (215.31,75.70)
    (223.03,76.17) (231.20,76.43) (239.81,76.48) (248.81,76.30) (258.19,75.88)
    (267.89,75.23) (277.87,74.34) (288.07,73.21) (298.02,71.89) (307.31,70.45)
    (315.92,68.90) (323.87,67.24) (330.84,65.57) (337.20,63.82) (342.98,61.99)
    (348.21,60.11) (352.92,58.19) (357.42,56.11) (361.44,54.02) (365.25,51.78)
    (368.63,49.55) (371.81,47.19) (374.81,44.70) (377.62,42.08) (380.22,39.33)
    (382.63,36.45) (384.83,33.46) (386.83,30.35) (388.62,27.14) (390.19,23.83)
    (391.55,20.44) (392.70,16.97) (393.62,13.44) (394.33,9.86) (394.82,6.25)
    (395.09,2.61) (395.14,0.00)};
   \draw[ovalink,line width=1.05bp] plot coordinates {%
    (120.47,0.00) (120.58,2.50) (120.91,5.01) (121.47,7.51) (122.24,10.01)
    (123.31,12.67) (124.62,15.32) (126.17,17.96) (128.08,20.74) (130.25,23.50)
    (132.67,26.23) (135.51,29.08) (138.63,31.88) (142.01,34.63) (145.66,37.30)
    (149.56,39.88) (153.69,42.37) (158.06,44.75) (162.65,47.01) (167.45,49.13)
    (172.45,51.10) (177.63,52.92) (182.98,54.57) (188.79,56.12) (194.75,57.48)
    (200.86,58.64) (207.10,59.60) (213.77,60.39) (220.54,60.97) (227.71,61.35)
    (234.96,61.52) (242.57,61.48) (250.53,61.22) (258.81,60.72) (267.70,59.97)
    (276.80,58.96) (285.75,57.75) (294.49,56.35) (302.67,54.82) (310.30,53.17)
    (317.35,51.42) (323.58,49.66) (329.27,47.82) (334.46,45.92) (339.15,43.96)
    (343.37,41.97) (347.36,39.84) (350.91,37.69) (354.23,35.42) (357.14,33.15)
    (359.84,30.78) (362.31,28.29) (364.44,25.85) (366.35,23.33) (368.06,20.73)
    (369.55,18.05) (370.83,15.30) (371.89,12.50) (372.74,9.65) (373.36,6.76)
    (373.77,3.85) (373.95,0.92) (373.96,0.00)};
  \end{scope}
 }
 \draw[ovalink,line width=.65bp,dash pattern=on 1.95bp off 1.3bp]
   (318.77,0) -- (318.77,51.04);
 \foreach \pt in {(66.40,0),(237.27,0),(395.14,0)}
   \fill[axisink] \pt circle (2bp);
 \foreach \pt in {(120.47,0),(373.96,0),(318.77,51.04)}
   \fill[ovalink] \pt circle (2bp);
 \begin{scope}[color=axisink]
  \node at (442.2,-2) {$x$};
  \node at (58,77.2) {$y$};
  \node[fill=white,inner sep=.4pt] at (55.9,-5.5) {$0$};
  \node at (237.2,-8.6) {$1$};
  \node at (405.6,-11) {$x_r$};
  \node at (171.9,77) {$\gamma_{h_s}$};
  \node at (317.8,-11.3) {$x_+(c)$};
 \end{scope}
 \node[ovalink] at (199,28) {$\gamma_h$};
 \node[ovalink] at (100.5,-10.1) {$x_-(h)$};
 \node[ovalink] at (354.3,-10.2) {$x_+(h)$};
\end{tikzpicture}%
}
 \caption{The period annulus of system~\eqref{eq:1.1} and the oval
 $\gamma_h$ for $\alpha=3/2$, $\beta=1/2$ and $h=V(9/5)$.
 The point $\big(x_+(c),\sqrt{2(h-c)}\big)$ illustrates the
 cut at $s=c$ in Lemma~\ref{lem:2.2}.}\label{fig:2}
\end{figure}
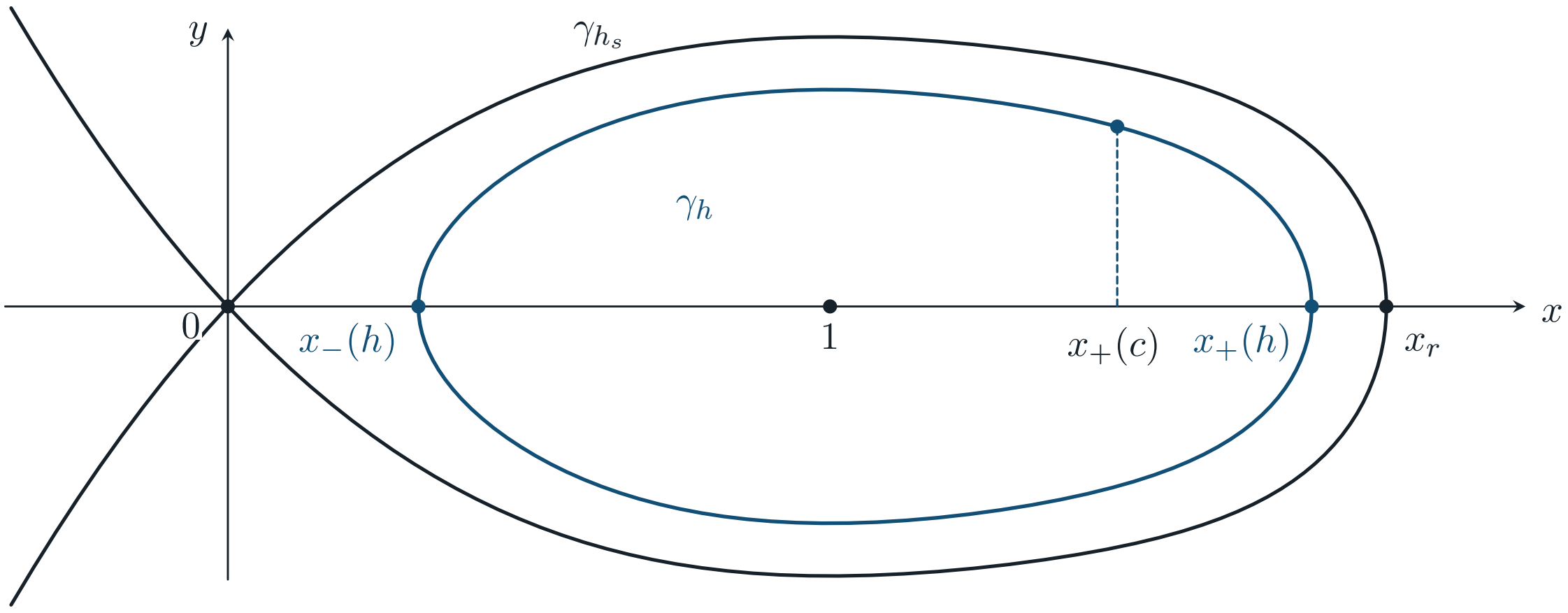

The only equilibria of~\eqref{eq:1.1} are $(0,0)$ and $(1,0)$. Since
\[
 f'(0)=-(\alpha^2+\beta^2)<0,\qquad
 f'(1)=(1-\alpha)^2+\beta^2>0,
\]
the origin is a hyperbolic saddle and $(1,0)$ is a nondegenerate
center. The potential decreases on $(0,1)$ and increases on
$(1,+\infty)$, so $V(x)=h_s$ has a unique solution $x_r>1$.
The energy of the saddle is
\[
 h_s=\int_0^1 x(1-x)\big((x-\alpha)^2+\beta^2\big)\dd x
     =\frac1{20}+\frac{\alpha^2-\alpha+\beta^2}{6}.
\]
The two separatrices to the right of the saddle form a homoclinic
loop at this energy. Its interior, with the center removed, is
the period annulus (Figure~\ref{fig:2}).

For $0<s<h_s$, let $x_-(s)<1<x_+(s)$ be the abscissas at which
$\gamma_s$ meets the $x$-axis. Both have potential value $s$.
To express the involution exchanging them as a reflection, take
$q=f'(1)$ and define
\[
 u=\begin{cases}
    -\sqrt{2V(x)/q},&0<x<1,\\
    0,&x=1,\\
    \sqrt{2V(x)/q},&1<x<x_r .
   \end{cases}
\]
Since $2V(x)/q$ has a double zero at $1$ with leading term
$(x-1)^2$, this coordinate is analytic there and
$u=(x-1)+O((x-1)^2)$. Elsewhere $\dd u/\dd x=f(x)/(qu)>0$.
Thus $u$ has an analytic inverse $x=1+\phi(u)$ on its range.
The points $1+\phi(u)$ and $1+\phi(-u)$ have the same potential
value $qu^2/2$. Reflection in $u=0$ therefore exchanges the
turning points and fixes the center.

\subsection{The period and its derivative}
Write $X(s)=x_+(s)-x_-(s)$ for the width of the oval $\gamma_s$.
The orbit spends equal time on the two halves of $\gamma_h$.
On the upper half, $\dot x=y=\sqrt{2(h-V(x))}$. As $x$ runs
from $x_-(h)$ to $1$ and then to $x_+(h)$, the potential
decreases from $h$ to zero and then increases to $h$. Changing
variables by $s=V(x)$ on each branch gives
\begin{equation}\label{eq:2.1}
\begin{aligned}
 T(h)&=\sqrt2\int_{x_-(h)}^{x_+(h)}
                 \frac{\dd x}{\sqrt{h-V(x)}}\\
     &=\sqrt2\int_0^h\frac{x_+'(s)-x_-'(s)}{\sqrt{h-s}}\dd s
       =\sqrt2\int_0^h\frac{X'(s)}{\sqrt{h-s}}\dd s .
\end{aligned}
\end{equation}
The second line pairs the two inverse branches at the same
potential value, as in the involution method of~\cite{GV2014,MV2009}.

\smallskip\noindent\textit{Dependence on energy and parameters.}
In studying bifurcations we vary $h,\alpha,\beta$ simultaneously.
For a regular oval the turning points $l=x_-(h)$ and $r=x_+(h)$
are simple roots of $h-V(x)$, so they depend analytically on all
three variables. Factoring out these roots gives
\[
 h-V(x)=(x-l)(r-x)B(x),\qquad B(x)>0\quad(l\le x\le r).
\]
Indeed, $h-V(x)>0$ in the interior, and at the endpoints
$B(l)=-f(l)/(r-l)>0$ and $B(r)=f(r)/(r-l)>0$.
The substitution $x=l+(r-l)t$ fixes the interval of integration
in~\eqref{eq:2.1} and yields
\[
 T(h)=\sqrt2\int_0^1
       \frac{\dd t}{\sqrt{t(1-t)}\sqrt{B(l+(r-l)t)}} .
\]
The coefficients of $B$ are analytic in $h,\alpha,\beta$, and
$B(l+(r-l)t)$ remains uniformly positive for $0\le t\le1$
under small changes of these variables. The singular factor
$1/\sqrt{t(1-t)}$ is integrable and independent of them.
It follows that $T$ is jointly analytic near every regular oval.
This argument also applies at $\beta=0$ if the limiting oval
is regular.

We now derive the analogue of~\eqref{eq:2.1} for $T'$.
\begin{lemma}\label{lem:2.1}
Let
\[
 \delta(x)=\left(\frac{V(x)}{f(x)^2}\right)',\qquad
 K(s)=\delta(x_+(s))-\delta(x_-(s)).
\]
At $x=1$ we use the analytic extension of $V/f^2$, which exists
because $V$ has a double zero and $f$ has a simple zero there.
For $0<s,h<h_s$ we have
\begin{equation}\label{eq:2.2}
 K(s)=X'(s)+2sX''(s),\qquad
 \sqrt2\,hT'(h)=\int_0^h\frac{K(s)}{\sqrt{h-s}}\dd s .
\end{equation}
Both $X(s)/\sqrt{s}$ and $K(s)/\sqrt{s}$ extend analytically
to $s=0$.
\end{lemma}

\begin{proof}
Since $V(x_\pm(s))=s$, two differentiations give
\[
 x_\pm'(s)=\frac1{f(x_\pm(s))},\qquad
 x_\pm''(s)=-\frac{f'(x_\pm(s))}{f(x_\pm(s))^3}.
\]
As $\delta=1/f-2Vf'/f^3$ wherever $f\ne0$, we obtain
$\delta(x_\pm(s))=x_\pm'(s)+2s x_\pm''(s)$. Subtraction gives
the first identity in~\eqref{eq:2.2}.

Near the center, $x_\pm(s)=1+\phi(\pm\sqrt{2s/q})$.
The even powers of $u$ in the Taylor series of $\phi$ cancel
in the difference. Hence
\[
 X(s)=2\sqrt{2s/q}+O(s^{3/2})
\]
and $X(s)/\sqrt s$ is analytic at zero. In $X'+2sX''$ the terms
in $s^{-1/2}$ cancel, leaving $\sqrt{s}$ times an analytic function.

To handle the singularity at $s=h$ when differentiating
\eqref{eq:2.1}, we fix the interval of integration. We give the
argument for a general numerator for later use in
Section~\ref{sec:3}.
Suppose $F$ is continuously differentiable on $(0,h_s)$ and
both $F(s)$ and $sF'(s)$ are $O(s^{-1/2})$ near zero. The
substitution $s=ht$ gives
\[
 \int_0^h\frac{F(s)}{\sqrt{h-s}}\dd s
     =\sqrt h\int_0^1\frac{F(ht)}{\sqrt{1-t}}\dd t .
\]
For $h$ in a compact subinterval of $(0,h_s)$, the integrand on
the right and its derivative with respect to $h$ are bounded
by a constant times $1/\sqrt{t(1-t)}$. We may therefore differentiate
under the integral sign. Applying the product rule and
returning to $s=ht$, we obtain
\begin{equation}\label{eq:2.3}
 h\frac{\dd}{\dd h}\int_0^h\frac{F(s)}{\sqrt{h-s}}\dd s
   =\int_0^h\frac{sF'(s)+F(s)/2}{\sqrt{h-s}}\dd s .
\end{equation}
The expansion of $X$ shows that $F=X'$ satisfies the required
bounds. Applying~\eqref{eq:2.3} to~\eqref{eq:2.1} now gives
the formula for $T'$ in~\eqref{eq:2.2}. This is the case $k=1$ of
\cite[Theorem~A]{MV2009} in the energy variable.
\end{proof}

\subsection{Two consequences of the integral representation}
In Section~\ref{sec:3} we will count the zeros of an integral
with the same kernel as in~\eqref{eq:2.2}. The following lemma
requires a sign condition on the derivative of the numerator
only where the numerator is positive.

\begin{lemma}\label{lem:2.2}
Let $R$ be real analytic on $(0,h_s)$, integrable at zero and
not identically zero. Suppose $R'(s)>0$ whenever $R(s)>0$.
Then the integral
\[
 \int_0^h\frac{R(s)}{\sqrt{h-s}}\dd s
\]
has at most one zero in $(0,h_s)$, and its derivative with
respect to $h$ is strictly positive at any such zero.
\end{lemma}

\begin{proof}
We follow the splitting argument of Liu and
Xiao~\cite[(2.7)--(2.8)]{LX2020}, also used
in~\cite[Section~3]{LLT2026}. If $R$ does not change sign,
the integral has the same strict sign for every $h>0$, since
a nonzero analytic function cannot vanish on an open interval.

Suppose $R$ takes both signs. On any interval where $R>0$,
the function is strictly increasing. A maximal such interval
must extend to $h_s$, since at an interior right endpoint
continuity would force $R$ to vanish. Thus the set where $R>0$
is a single interval $(c,h_s)$ with $0<c<h_s$. We have
$R(c)=0$ and $R\le0$ on $(0,c)$. By analyticity, the integral
is strictly negative for $0<h\le c$.

For $h>c$, split the integral at $c$ and integrate the second
part by parts. The boundary term $-2R(s)\sqrt{h-s}$ vanishes
at both ends of $[c,h]$, giving
\[
 \int_0^h\frac{R(s)}{\sqrt{h-s}}\dd s
 =\int_0^c\frac{R(s)}{\sqrt{h-s}}\dd s
   +2\int_c^h R'(s)\sqrt{h-s}\dd s .
\]
The first integral now has fixed limits with $c<h$. In the
second, the integrand vanishes at $s=h$ and its derivative
with respect to $h$ has an integrable singularity. Therefore
\[
 \frac{\dd}{\dd h}\int_0^h\frac{R(s)}{\sqrt{h-s}}\dd s
 =-\frac12\int_0^c\frac{R(s)}{(h-s)^{3/2}}\dd s
   +\int_c^h\frac{R'(s)}{\sqrt{h-s}}\dd s>0 .
\]
The first term is nonnegative because $R\le0$ on $(0,c)$,
and the second is positive because $R'>0$ on $(c,h)$.
This proves the claim.
\end{proof}

In Section~\ref{sec:4} we will show that $T'$ takes a negative
value by testing the derivative of $X(s)/\sqrt s$ at a single
level. The next lemma gives a local form of the
width criterion in~\cite[Theorem~2.6]{MV2009}
and~\cite[Theorem~A(c)]{GV2014}.

\begin{lemma}\label{lem:2.3}
If $2sX'(s)-X(s)<0$ at some $s\in(0,h_s)$, then $T'(h)<0$
at some $h\in(0,s)$.
\end{lemma}

\begin{proof}
The key is to integrate~\eqref{eq:2.2} once more against the same kernel.
For $0<t<s$, the substitution $h=t+(s-t)\sin^2\theta$ gives
\[
 \int_t^s\frac{\dd h}{\sqrt{(s-h)(h-t)}}
     =2\int_0^{\pi/2}\dd\theta=\pi .
\]
Multiply the second identity in \eqref{eq:2.2} by
$1/\sqrt{s-h}$ and integrate in $h$ from zero to $s$.
By the preceding identity the double integral of the absolute
value is $\pi\int_0^s|K(t)|\dd t$, finite by Lemma~\ref{lem:2.1}.
Fubini's theorem gives
\[
\begin{aligned}
 \sqrt2\int_0^s\frac{hT'(h)}{\sqrt{s-h}}\dd h
 &=\int_0^s\!\int_0^h
       \frac{K(t)}{\sqrt{(s-h)(h-t)}}\dd t\dd h\\
 &=\int_0^s K(t)\!\int_t^s
       \frac{\dd h}{\sqrt{(s-h)(h-t)}}\dd t
   =\pi\int_0^s K(t)\dd t .
\end{aligned}
\]
By Lemma~\ref{lem:2.1},
\[
 (2sX'(s)-X(s))'=K(s),\qquad
 2sX'(s)-X(s)=O(s^{3/2})\quad\text{as }s\to0^+ .
\]
Thus the weighted integral of $T'$ on the left equals
$\pi(2sX'(s)-X(s))<0$. Since $h/\sqrt{s-h}>0$ on $(0,s)$,
$T'$ must be negative somewhere on that interval.
\end{proof}

\subsection{Signs near the center and the saddle}
At the center we need to identify the parameters for which
a critical period can enter the annulus. At the saddle we need
a sign estimate that remains valid as the parameters vary.

Recall that $q=f'(1)=(1-\alpha)^2+\beta^2$.
Expanding the restoring force at the center gives
\[
 f(1+z)=qz+qAz^2+qBz^3+z^4,\qquad
 A=1+\frac{2(1-\alpha)}q,\qquad B=\frac{3-2\alpha}{q}.
\]
In these variables the polynomial of Section~\ref{sec:1} is
$\Delta=q^2(10A^2-9B)$. It also determines the sign of
$\delta'(1)$. Indeed, division of the Taylor series gives
\[
 \frac{V(1+z)}{f(1+z)^2}
 =\frac1q\left(\frac12-\frac{2A}3z
              +\frac{10A^2-9B}{12}z^2+O(z^3)\right).
\]
Consequently $\delta(1)=-2A/(3q)$ and $\delta'(1)=\Delta/(6q^3)$.

\begin{lemma}\label{lem:2.4}
Near the center, $T'$ has the sign of $\Delta$ when
$\Delta\ne0$. When $\Delta=0$, it is positive near the center
if $0\le A\le\rho$ and negative otherwise. Near the homoclinic
loop, $T'$ is always positive.
\end{lemma}

\begin{proof}
\textit{The center.}
We evaluate the first three derivatives of $T$ at zero, since the
first two may vanish simultaneously. Integrating the expansion
of $f$ with $z=x-1$ gives the coordinate of Section~\ref{sec:turning} as
\[
 u=z\left(1+\frac{2A}3z+\frac B2z^2+\frac{2}{5q}z^3\right)^{1/2}.
\]
Write its inverse as $z=\phi(u)=\sum_{j\ge1}a_ju^j$,
where $a_1=1$. Since $V(x)=qu^2/2$, the two changes of
variables $x=1+\phi(u)$ and $u=\sqrt{2h/q}\sin\theta$
in \eqref{eq:2.1} yield
\[
 T(h)=\frac2{\sqrt q}\int_{-\pi/2}^{\pi/2}
        \phi'\big(\sqrt{2h/q}\sin\theta\big)\dd\theta .
\]
For small $h$ the Taylor series of $\phi'$ converges uniformly
on the interval of integration. Odd powers of $\sin\theta$
integrate to zero, while the mean values of its second, fourth
and sixth powers are $1/2$, $3/8$ and $5/16$. Termwise
integration gives an analytic extension to $h=0$ with
\[
 T(h)=\frac{2\pi}{\sqrt q}\left(1+3a_3\frac hq
  +\frac{15}2a_5\frac{h^2}{q^2}
  +\frac{35}2a_7\frac{h^3}{q^3}+O(h^4)\right).
\]

By the Lagrange inversion formula, $ja_j$ is the coefficient
of $z^{j-1}$ in the expansion of
\[
 \left(1+\frac{2A}3z+\frac B2z^2+\frac2{5q}z^3\right)^{-j/2}.
\]
For $j=3$, for instance, the linear and quadratic terms of the
binomial expansion give
\[
 3a_3=-\frac32\frac B2
     +\frac{(-3/2)(-5/2)}2\left(\frac{2A}3\right)^2
     =\frac{\Delta}{12q^2}.
\]
For $j=5$ we obtain
\[
 a_5=\frac{77A^4}{216}-\frac{7A^2B}{8}
              +\frac{7A}{15q}+\frac{7B^2}{32}.
\]
Differentiating the expansion of $T$ now gives
\begin{equation}\label{eq:2.4}
 T'(0)=\frac{\pi\Delta}{6q^{7/2}},\qquad
 T''(0)=\frac{30\pi a_5}{q^{5/2}},\qquad
 T'''(0)=\frac{210\pi a_7}{q^{7/2}}.
\end{equation}
The first formula determines the sign of $T'$ when $\Delta\ne0$.

\smallskip\noindent\textit{The case $\Delta=0$.}
Here $T'(0)=0$ and $B=10A^2/9=A-1+1/q$.
Substitution in $a_5$ gives
$a_5=7A/(15q)-28A^4/81$. Hence
\begin{equation}\label{eq:2.5}
\begin{aligned}
 T''(0)&=\frac{14\pi A}{27q^{5/2}}\left(\frac{27}q-20A^3\right)\\
       &=-\frac{14\pi A}{27q^{5/2}}(20A^3-30A^2+27A-27).
\end{aligned}
\end{equation}
The cubic has derivative $60(A-1/2)^2+12>0$ and vanishes
at $\rho$. Thus $T''(0)>0$ for $0<A<\rho$ and $T''(0)<0$
for $A<0$ or $A>\rho$. At $A=0$ and $A=\rho$, we also have
$T''(0)=0$. Taking $j=7$ in the inversion formula with
$B=10A^2/9$ gives
\[
 a_7=\frac{22A^6}{81}-\frac{11A^3}{45q}+\frac{9}{50q^2}
     =\frac{1100A^6-990A^3/q+729/q^2}{4050}>0 .
\]
Indeed, the quadratic $1100(qA^3)^2-990qA^3+729$ has negative
discriminant. Thus $T'''(0)>0$ at both exceptional values,
and $T'(h)>0$ for small $h>0$.

\smallskip\noindent\textit{A uniform estimate near the saddle.}
We isolate the singular part of the period integral near a
nondegenerate maximum of the potential. The estimate below
also applies after the rescaling in Section~\ref{sec:5}.
Suppose $U(z)=az^2/2+O(z^3)$ is analytic in $z$ and the parameters,
which range over a compact set on which $a$ has a strictly
positive lower bound. Choose $d>0$ sufficiently small that $U'>0$
on $(0,d]$ for all these parameters. For $0<e<U(d)$ consider
\[
 L(e)=\sqrt2\int_{U^{-1}(e)}^d\frac{\dd z}{\sqrt{U(z)-e}},
\]
where the inverse is taken on $[0,d]$. We claim that
$L(e)=-a^{-1/2}\log e+E(e)$, with the uniform bounds
\begin{equation}\label{eq:saddle}
 E=O(1),\qquad E'=O(1+|\log e|),\qquad E''=O(1/e)
 \quad\text{as }e\to0^+ .
\end{equation}
These bounds hold also after one differentiation with respect
to any parameter at fixed $e$.

To prove the claim, use $v=\sqrt{2U(z)}$ for $z\ge0$ and
write $b=\sqrt{2U(d)}$. Since $v=\sqrt a\,z+O(z^2)$,
the inverse is analytic and $\dd z/\dd v=a^{-1/2}+vB(v)$
for some analytic function $B$. The constant term contributes
\[
 \frac{2}{\sqrt a}\int_{\sqrt{2e}}^b
                \frac{\dd v}{\sqrt{v^2-2e}}
 =-\frac{\log e}{\sqrt a}
   +\frac2{\sqrt a}\log\!\left(\frac{b+\sqrt{b^2-2e}}{\sqrt2}\right).
\]
The second term on the right is analytic at $e=0$.
For the remaining integral let $t=\sqrt{v^2-2e}$. Then
\[
 2\int_{\sqrt{2e}}^b\frac{vB(v)}{\sqrt{v^2-2e}}\dd v
   =2\int_0^{\sqrt{b^2-2e}} B(\sqrt{t^2+2e})\dd t .
\]
For small $e$ the upper limit is bounded above and away from
zero, so all boundary terms from differentiation are bounded.
To estimate the integrand, write $v=\sqrt{t^2+2e}$.
The first two derivatives of $B(v)$ with respect to $e$ are
\[
 \frac{B'(v)}{v},\qquad
 \frac{B''(v)}{v^2}-\frac{B'(v)}{v^3}.
\]
Their absolute values are bounded by constant multiples of
$(t^2+2e)^{-1/2}$ and $(t^2+2e)^{-3/2}$, respectively. For
any fixed $b_1>0$ we have
\[
 \int_0^{b_1}\frac{\dd t}{\sqrt{t^2+2e}}
 =\log\frac{b_1+\sqrt{b_1^2+2e}}{\sqrt{2e}},\qquad
 \int_0^{b_1}\frac{\dd t}{(t^2+2e)^{3/2}}
 =\frac{b_1}{2e\sqrt{b_1^2+2e}} .
\]
Choosing $b_1$ larger than all the upper limits gives
\eqref{eq:saddle}. At fixed $e$ a parameter derivative acts
only on the analytic coefficients, $B$ and the upper limit.
The same estimates therefore hold for this derivative.

\smallskip\noindent\textit{The homoclinic loop.}
For system~\eqref{eq:1.1} take $U(x)=h_s-V(x)$,
$a=\alpha^2+\beta^2$ and $e=h_s-h$. The remainder of the period
integral, from $d$ to $x_+(h)$, is analytic near $h_s$. Indeed,
the right turning point is simple, and the substitution
$x=x_+(h)-t^2$ removes its square-root singularity.
Since $\dd e/\dd h=-1$, we conclude that
\[
 T'(h)=\frac1{e\sqrt a}+O(1+|\log e|),\qquad e=h_s-h .
\]
It follows that
\begin{equation}\label{eq:2.7}
 \lim_{h\to h_s^-}(h_s-h)T'(h)=\frac1{\sqrt{\alpha^2+\beta^2}} .
\end{equation}
This positive limit is uniform on compact parameter sets with $\beta\ne0$.
\end{proof}

\section{The sharp upper bound}\label{sec:3}
We prove Theorem~\ref{thm:1.1} by studying the shape of $D T'$.
The choice of $D$ serves two purposes. It preserves the zeros
of $T'$ with their multiplicities and simplifies the comparison
of the two turning points in the integral for $T'$.

\subsection{The quadratic weight}
Recall from~\eqref{eq:2.2} that $K(s)$ compares the values of
$(V/f^2)'$ at the two turning points $x_\pm(s)$. To simplify
this comparison, we first remove the poles of $V/f^2$ at the
two nonreal zeros of $f$. Write
\[
 V(\alpha+i\beta)=a+ib,\qquad D(h)=(h-a)^2+b^2 .
\]
At $x=\alpha\pm i\beta$ both $D(V(x))$ and its derivative
$2(V(x)-a)f(x)$ vanish. Hence $D(V(x))$ is divisible by
$((x-\alpha)^2+\beta^2)^2$. Since $V$ has a double zero at
$x=1$, the only possible pole of $V D(V)/f^2$ is at $x=0$.

We also need $D(h)>0$ on the whole interval $[0,h_s]$.
If $D(h)=0$, then $V(\alpha+i\beta)=V(\alpha-i\beta)=h$.
Both nonreal points would be multiple roots of $V(x)-h$,
since $V'=f$ vanishes there. For $0<h<h_s$ the two turning
points give two more roots. At $h=0$ or $h=h_s$ the center
or the saddle gives a double real root. In every case the
quintic $V(x)-h$ would have at least six roots counted with
multiplicity, a contradiction.

\subsection{An integral for the weighted derivative}
The cancellation above takes place at the variable level
$s=V(x)$, whereas we want to multiply $T'(h)$ by $D(h)$.
The identity
\[
 D(h)-D(s)=(h-s)(h+s-2a)
\]
allows us to pass from one weight to the other. The extra
factor $h-s$ makes it possible to integrate by parts and
retain the kernel $1/\sqrt{h-s}$ of~\eqref{eq:2.2}.

\begin{lemma}\label{lem:3.1}
Let $U(s)=\int_0^s X(t)\dd t$ and define
\begin{equation}\label{eq:weight}
\begin{aligned}
 J(s)&=D(s)K(s)+(s-a)\big(2sX'(s)-X(s)\big)
                    -\tfrac14\big(2sX(s)-3U(s)\big),\\
 4R(s)&=2sJ'(s)-J(s).
\end{aligned}
\end{equation}
Then, for $0<h<h_s$,
\begin{equation}\label{eq:3.2}
\begin{aligned}
 \sqrt2\,hD(h)T'(h)&=\int_0^h\frac{J(s)}{\sqrt{h-s}}\dd s,\\
 h^2\big(DT'\big)'(h)&=\sqrt2\int_0^h\frac{R(s)}{\sqrt{h-s}}\dd s .
\end{aligned}
\end{equation}
\end{lemma}

\begin{proof}
To prove the first identity, multiply~\eqref{eq:2.2} by $D(h)$ and split the weight as above.
This gives
\[
\begin{aligned}
 \sqrt2\,hD(h)T'(h)
   =\int_0^h\frac{D(s)K(s)}{\sqrt{h-s}}\dd s+\int_0^h(h+s-2a)\sqrt{h-s}\,K(s)\dd s .
\end{aligned}
\]
For the second integral we use two successive primitives of $K$,
\[
 \big(2sX'(s)-X(s)\big)'=K(s),\qquad
 \big(2sX(s)-3U(s)\big)'=2sX'(s)-X(s).
\]
Both primitives vanish at zero by the expansion of $X$
in Lemma~\ref{lem:2.1}. At the other endpoint the factor
$\sqrt{h-s}$ vanishes. Since
\[
 \frac{\dd}{\dd s}\big((h+s-2a)\sqrt{h-s}\big)
    =\frac12\sqrt{h-s}-\frac{s-a}{\sqrt{h-s}},
\]
the first integration by parts gives
\[
\begin{aligned}
 &\int_0^h(h+s-2a)\sqrt{h-s}\,K(s)\dd s\\
 &\quad=\int_0^h\frac{(s-a)(2sX'(s)-X(s))}{\sqrt{h-s}}\dd s
        -\frac12\int_0^h(2sX'(s)-X(s))\sqrt{h-s}\dd s .
\end{aligned}
\]
In the last term, a second integration by parts gives
\[
 -\frac12\int_0^h(2sX'(s)-X(s))\sqrt{h-s}\dd s
    =-\frac14\int_0^h\frac{2sX(s)-3U(s)}{\sqrt{h-s}}\dd s .
\]
Combining the three contributions proves the first identity
in \eqref{eq:3.2}.

For the second identity in~\eqref{eq:3.2}, we differentiate the first one.
By Lemma~\ref{lem:2.1}, $J(s)=\sqrt s\,j(s)$ with $j$ analytic
near zero. Thus $J$ satisfies the bounds in~\eqref{eq:2.3}.
Multiplying the differentiated identity by $h$ and subtracting
the original one cancels the term $\sqrt2\,hD(h)T'(h)$ and gives
\[
 \sqrt2\,h^2(DT')'(h)
 =\int_0^h\frac{sJ'(s)-J(s)/2}{\sqrt{h-s}}\dd s
 =2\int_0^h\frac{R(s)}{\sqrt{h-s}}\dd s .
\]
This proves the second identity.
\end{proof}

The cancellation in the first integral is now explicit.
At $x=x_\pm(s)$ the product rule gives
\[
 \left(\frac{V(x)D(V(x))}{f(x)^2}\right)'
     =D(s)\delta(x)+\frac{2s(s-a)}{f(x)} .
\]
Subtracting the values at $x_+(s)$ and $x_-(s)$ gives
$D(s)K(s)+2s(s-a)X'(s)$, precisely the terms of $J$ in
\eqref{eq:weight} that involve derivatives of the width.

\subsection{The sign condition}
The second integral in~\eqref{eq:3.2} has the form studied
in Lemma~\ref{lem:2.2}. Its numerator $R$ is real analytic
on $(0,h_s)$. Near zero, the representation $J(s)=\sqrt s\,j(s)$
gives $R(s)=s^{3/2}j'(s)/2$, so $R$ is integrable there.
Lemma~\ref{lem:2.2} requires control of $R'$ only on the set
where $R$ is positive.

\begin{lemma}\label{lem:3.2}
For $0<s<h_s$, we have $R'(s)>0$ whenever $R(s)>0$.
\end{lemma}

We prove Lemma~\ref{lem:3.2} in Appendix~\ref{app:comparison}.
At each level we normalize the two turning points to $-1$ and
$1$. Their equal potential values determine the position of
the center. In these coordinates we compare $R'$ with a
positive multiple of $R$ over the entire parameter range.
This avoids having to locate the zeros of $R$.

\subsection{Proof of Theorem~\ref{thm:1.1}}
\begin{proof}[The upper bound]
Let $Y(h)=D(h)T'(h)$. Since $D(h_s)>0$, the saddle estimate
\eqref{eq:2.7} gives $Y(h)\to+\infty$ as $h\to h_s$ from
below. In particular, $Y$ is nonconstant, so the second
identity in~\eqref{eq:3.2} rules out $R\equiv0$.

We may now apply Lemmas~\ref{lem:2.2} and~\ref{lem:3.2}
to that identity. The integral on the right has at most one
zero, and its derivative is positive at any such zero.
Since $h^2>0$, the same zero count holds for $Y'$. If
$Y'(h_0)=0$, differentiation at $h_0$ gives
\[
 h_0^2Y''(h_0)
    =\sqrt2\left.\frac{\dd}{\dd h}
       \int_0^h\frac{R(s)}{\sqrt{h-s}}\dd s\right|_{h=h_0}>0 .
\]
Indeed, the other term on the left is $2h_0Y'(h_0)=0$.

If $Y'$ has no zero, its sign is constant and must be positive
because $Y$ tends to $+\infty$ at the right endpoint. Otherwise $Y'$
is negative to the left of $h_0$ and positive to the right.
Thus $Y$ decreases to a unique nondegenerate minimum and
then increases.

Since $D>0$, the functions $Y$ and $T'$ have the same signs
and the same zeros with the same multiplicities. Two distinct
zeros must lie on opposite sides of the minimum of $Y$ and
are both simple. The successive signs of $T'$ are then
positive, negative and positive, so $T$ has a local maximum
followed by a local minimum. A multiple zero can occur only
at $h_0$, where $T'(h_0)=T''(h_0)=0$ and
\[
 D(h_0)T'''(h_0)=Y''(h_0)>0 .
\]
Such a zero has multiplicity exactly two, and there can be
no other zero.

\smallskip\noindent\textit{Sharpness.}
Fix $\alpha\in(0,5/2)\setminus\{1\}$ and let
$\varepsilon=|\beta|$. We compare the orbit through
$(\alpha,0)$ with an orbit of higher energy and with the center.
As $\varepsilon\to0^+$, only the first of these three periods
becomes unbounded.

At $\beta=0$ we have
\[
 V(\alpha)>0,\qquad
 V(\alpha)-V(0)=\alpha^4(2\alpha-5)/60<0 .
\]
Choose a fixed $h_1$ with $V(\alpha)<h_1<h_s$. These inequalities
persist for small $\varepsilon>0$. Since $\alpha\ne1$, the
center remains nondegenerate and $T(0)=2\pi/\sqrt q$ stays
bounded. The inequality $h_1>V(\alpha)$ keeps the two turning
points at energy $h_1$ away from the additional zero of $f$
at $\beta=0$. The factorization following~\eqref{eq:2.1}
therefore bounds $T(h_1)$ uniformly by a constant times
$\int_0^1[t(1-t)]^{-1/2}\dd t=\pi$.

Now consider the orbit with a turning point at $\alpha$.
On the segment of length $\varepsilon$ from $\alpha$ towards
the center, $|f(x)|\le 2C\varepsilon^2$ for a fixed $C>0$.
Writing $r=|x-\alpha|$, we have
$0<V(\alpha)-V(x)\le 2C\varepsilon^2r$ for $0<r\le\varepsilon$.
Hence
\[
 T(V(\alpha))\ge\sqrt2\int_0^\varepsilon
               \frac{\dd r}{\sqrt{2C\varepsilon^2r}}
        =\frac2{\sqrt{C\varepsilon}} .
\]
The lower bound tends to infinity as $\varepsilon\to0^+$.
The estimates are uniform for $\alpha$ in a sufficiently small
neighborhood of the chosen value. For small $\varepsilon>0$,
we therefore have
\[
 T(0)<T(V(\alpha))\qquad\text{and}\qquad T(h_1)<T(V(\alpha)).
\]
The mean value theorem gives a point in $(0,V(\alpha))$ where
$T'>0$ and a point in $(V(\alpha),h_1)$ where $T'<0$. Since
$T'>0$ again near $h_s$, continuity gives two distinct zeros.
The upper bound forces both to be simple. They persist under
small perturbations of the parameters.
\end{proof}

We record the counting criterion used in Section~\ref{sec:4}.
When $\Delta\le0$, the sign of $T'$ near the center suffices.
When $\Delta>0$, we also need the sign of $D T'$ at its
minimum, if one exists.

\begin{corollary}[Counting critical periods]\label{cor:3.3}
If $T'<0$ near the center, then $T$ has just one critical point,
a nondegenerate minimum. If $\Delta=0$ and $T'>0$ near the
center, then $T'(h)>0$ for every $0<h<h_s$.

Suppose that $\Delta>0$. If $(DT')'$ has no zero, then $T'>0$.
If $(DT')'(h_0)=0$, then the sign of $T'(h_0)$
determines the number of critical periods.
\[
 \begin{array}{c@{\qquad}l}
 T'(h_0)>0 &\text{no critical periods},\\
 T'(h_0)=0 &\text{one double critical period},\\
 T'(h_0)<0 &\text{two simple critical periods}.
 \end{array}
\]
\end{corollary}
\begin{proof}
When $T'$ has opposite signs at the two ends, the count with
multiplicities in Theorem~\ref{thm:1.1} allows only one simple
zero. When $\Delta=0$ and $T'>0$ near the center, $DT'$ starts
at zero and is positive immediately to its right. Its derivative
can change sign only from negative to positive, so $DT'$ remains
positive. Finally, when $\Delta>0$, the function $DT'$ is positive
near both ends. If it has an interior minimum, this minimum is
unique and its sign is the sign of $T'(h_0)$.
\end{proof}

\section{Monotonicity and the number of critical periods}\label{sec:4}

We now locate the parameter regions in Theorem~\ref{thm:1.2}.
Two comparisons of the turning points play different roles.
Positivity of $K$ at every energy gives monotonicity by
\eqref{eq:2.2}. To prove the existence of two critical periods
when $T'$ is positive near both ends, Lemma~\ref{lem:2.3}
requires a width estimate at just one energy.

\subsection{Comparison at equal potential values}\label{sec:monotonicity}
Write $x_+(s)=1+u$ and $x_-(s)=1-v$, so that
$u>0$, $0<v<1$ and $V(1+u)=V(1-v)=s$.
Since the kernel in \eqref{eq:2.2} is positive, it suffices for
monotonicity to show that
\begin{equation}\label{eq:4.1}
 K(s)=\delta(1+u)-\delta(1-v)>0
\end{equation}
for every such pair. We use this comparison in cases (ii)--(iv)
below. In case (i), Schaaf's criterion applies directly.
Recall that $q=f'(1)>0$ and $qA=(\alpha-2)^2+\beta^2-1$.

\begin{lemma}\label{lem:4.1}
For each of the following parameter ranges, $T'(h)>0$
throughout $(0,h_s)$.
\[
\begin{array}{ll}
 \mathrm{(i)}\ \alpha\le0, &
 \mathrm{(ii)}\ \alpha\ge3/2,\quad A\ge0,\\[3pt]
 \mathrm{(iii)}\ \alpha\ge5/2,\quad A<0, &
 \mathrm{(iv)}\ 3/2<\alpha<5/2,\quad A<0,\quad\beta^2\ge3/4.
\end{array}
\]
\end{lemma}

\begin{proof}
\textit{(i) Schaaf's criterion.}
For $\alpha\le0$, we verify the two conditions of
Schaaf's criterion~\cite{Schaaf1985} in the form given
in~\cite[Theorem~2.2]{MRV2017}. On $(0,x_r)$ we need
$S=5(f'')^2-3f'f'''>0$ wherever $f'>0$, and $ff''<0$
wherever $f'=0$.

For $0<x\le1/2$ we have
\[
 f'(x)=(2x-1)\big((x-\alpha)^2+\beta^2\big)+2x(x-1)(x-\alpha)<0.
\]
For $x\ge1/2$, the inequalities $f''(1/2)=2(\alpha^2-\alpha+\beta^2)>0$
and $f'''(x)=6(4x-1-2\alpha)>0$ imply $f''(x)>0$.
Since $f'(1)=q>0$, the only positive zero of $f'$ lies in
$(1/2,1)$, where $f<0<f''$. It remains to check the sign of $S$
to the right of that zero. Using $f^{(4)}=24$, we obtain
\[
 S'=7f''f'''-3f'f^{(4)},\qquad S''=7(f''')^2+4f''f^{(4)}.
\]
At $x=1/2$ the signs of $f'$, $f''$ and $f'''$ give $S>0$ and
$S'>0$. Since $S''>0$ on $[1/2,\infty)$, both inequalities
persist there. This proves~(i).

\smallskip\noindent\textit{A formula for the comparison in (ii)--(iv).}
We write $\delta(1+z)$ as a sum of two fractions. The first has
an even numerator, and the second has the sign of $z$ wherever
$M(z)>0$, with $M$ defined below.
Let $z=x-1$ and $d=2\alpha-3=-qB$. Write $f(1+z)=zp(z)$, where
\[
 p(z)=(1+z)\big((1+z-\alpha)^2+\beta^2\big)
     =q+qAz-dz^2+z^3.
\]
In particular $p(z)>0$ for $z>-1$. Integration gives
\begin{equation}\label{eq:4.2}
 2V(1+z)=z^2p(z)-z^3\left(\frac{qA}{3}-\frac d2 z+\frac35 z^2\right).
\end{equation}
Substituting \eqref{eq:4.2} and $f'(1+z)=p(z)+zp'(z)$ into
$\delta=1/f-2Vf'/f^3$ cancels the two terms in $1/(zp(z))$.
We obtain
\[
 p(z)^3\delta(1+z)
 =-p(z)p'(z)
  +\left(\frac{qA}{3}-\frac d2z+\frac35z^2\right)
    \big(p(z)+zp'(z)\big).
\]
Separating the term $3dzp(z)/2$ from the other multiples of $p(z)$ gives
\begin{equation}\label{eq:4.3}
 \delta(1+z)=\frac{-2qA/3-12z^2/5}{p(z)^2}
             +\frac{zM(z)}{p(z)^3},
\end{equation}
where
\begin{equation}\label{eq:4.4}
 M(z)=\frac32 dp(z)
 +\left(\frac{qA}{3}-\frac d2 z+\frac35z^2\right)
 (qA-2dz+3z^2).
\end{equation}
Expanding this expression gives a second useful form,
\begin{equation}\label{eq:4.5}
\begin{aligned}
 M(z)={}&d\left(\frac32 q-\frac12 dz^2-\frac65z^3\right)
          +\frac{dqAz}{3}\\
       &+\frac{(qA)^2}{3}+\frac85 qAz^2+\frac95z^4 .
\end{aligned}
\end{equation}

\smallskip\noindent\textit{(ii) Direct comparison of the two turning points.}
Here $d\ge0$ and $qA\ge0$. We first determine which turning
point is closer to the center. Since
\[
 V(1+v)-V(1-v)=2v^3\left(\frac{qA}{3}+\frac{v^2}{5}\right)>0,
\]
the identity $V(1+u)=V(1-v)$ and monotonicity of $V$ to the
right of $1$ give $u<v$. In particular,
\[
 p(u)-p(-v)=qA(u+v)+d(v^2-u^2)+u^3+v^3>0.
\]
Thus at $z=u$ the first fraction in \eqref{eq:4.3} has a
less negative numerator and a larger denominator than at $z=-v$.
It remains to show that $M$ is positive at both points.

At $-v$ both factors in the product in \eqref{eq:4.4} are positive.
At $u$ we use \eqref{eq:4.5}. Since $p(-v)=q-qAv-dv^2-v^3>0$,
we have $du^2+u^3<dv^2+v^3<q$. Hence
\[
 \frac32q-\frac12du^2-\frac65u^3
 \ge\frac32q-\frac65(du^2+u^3)>\frac{3q}{10}.
\]
It follows that $M(u)>0$. The second fraction in \eqref{eq:4.3}
is therefore positive at $u$ and negative at $-v$, proving \eqref{eq:4.1}.

\smallskip\noindent\textit{(iii) Comparison with the center.}
Here $A<0$, so the preceding argument need not give $u<v$.
Instead we show that $\delta(1-v)<\delta(1)<\delta(1+u)$.
The assumption $\alpha\ge5/2$ gives
\[
 0<-A=\frac{2(\alpha-1)}q-1\le\frac2{\alpha-1}-1\le\frac13,
 \qquad 2\le d<q,
\]
where the last inequality follows from $q-d=(\alpha-2)^2+\beta^2$.

For the left turning point we first bound $M(-v)$ from below.
At $z=-v$ the first parenthesis in \eqref{eq:4.5} exceeds
$q$ because $dv^2<q$. The only negative term outside this
parenthesis is $8qAv^2/5\ge-8q/15$. Thus
\[
 M(-v)>dq-\frac8{15}q\ge\frac{11}{15}dq.
\]
Write $p_-=p(-v)$. Since $\delta(1)=-2A/(3q)$, we obtain from
\eqref{eq:4.3}
\[
 p_-^3\big(\delta(1-v)-\delta(1)\big)
 =-\frac{2A}{3q}p_-(q^2-p_-^2)-\frac{12}{5}v^2p_- -vM(-v).
\]
If $p_-\ge q$, the first term is nonpositive and the other two
are negative. If $p_-<q$, the first term is positive. To bound
it we use $A<0$, $v<1$ and $d\ge2$, which give
\[
 q-p_-=qAv+dv^2+v^3\le\frac32dv^2,\qquad
 p_-(q^2-p_-^2)\le 2q^2(q-p_-).
\]
Together with $-A\le1/3$ and the lower bound for $M(-v)$, this gives
\[
 p_-^3\big(\delta(1-v)-\delta(1)\big)
 <\tfrac23dqv^2-\tfrac{11}{15}dqv<0.
\]

For the right turning point, first suppose that $0<u\le1$.
Since $d\ge2$ and $qA<0$, we have $p(u)-q=u(qA-u(d-u))<0$.
Moreover,
\[
 \frac32d-\frac{12}{5}u\ge0,\qquad
 \frac{qA}{3}-\frac d2 u+\frac35u^2<0,\qquad
 p'(u)=qA-2du+3u^2<0.
\]
The first inequality ensures that the contribution of
$3dp(u)/2$ in \eqref{eq:4.4} offsets the negative term
$-12u^2/(5p(u)^2)$ in \eqref{eq:4.3}. The remaining product
in \eqref{eq:4.4} is positive. Hence
\[
 \delta(1+u)>\frac{-2qA}{3p(u)^2}>\frac{-2A}{3q}.
\]

Now suppose that $u>1$. We use the restriction on the energy
to show that $f'(1+u)<0$, which will give
$\delta(1+u)>1/f(1+u)$. Indeed, $V(1+u)<V(0)$ gives $G(u)<0$,
where
\[
\begin{aligned}
 G(z)&=\frac{60\big(V(1+z)-V(0)\big)}{(1+z)^2}\\
     &=12z^3+(21-30\alpha)z^2+6z-3
         +10(2z-1)(\alpha^2-\alpha+\beta^2).
\end{aligned}
\]
Since
\[
 G(3/2)=\tfrac{25}2(\alpha-5/2)+20\big((\alpha-5/2)^2+\beta^2\big)>0
\]
and $V$ is increasing to the right of $1$, we have $1<u<3/2$.
The coefficients of $\beta^2$ in $G(u)$ and $f'(1+u)$ are
$10(2u-1)$ and $1+2u$, respectively. Eliminating $\beta^2$ gives
\[
\begin{aligned}
 &(1+2u)G(u)-10(2u-1)f'(1+u)\\
 &\quad=2(u+1)\big((3-2u)(14u^2-9u-3)
             +5(\alpha-5/2)(6u^2-3u-1)\big)>0 .
\end{aligned}
\]
Both quadratics on the right are positive at $u=1$ and
increasing for $u>1$. Hence $G(u)<0$ forces $f'(1+u)<0$.
Also $p(u)<q$ since $u<3/2<d$ and $A<0$. Recalling
$\delta(1)=-2A/(3q)$ and $-A\le1/3$, we conclude that
\[
 \delta(1+u)>\frac{1}{f(1+u)}
 =\frac1{up(u)}>\frac2{3q}>\delta(1).
\]

\smallskip\noindent\textit{(iv) Comparison when $3/2<\alpha<5/2$ and $\beta^2\ge3/4$.}
The turning points can now occur in either order of distance
from the center. The key observation is that when $u>v$, the
energy identity bounds $u-v$.

Let $c=-qA$. Then $0<d<2$, $p(z)=q-cz-dz^2+z^3$ and
\[
 0<c=1-(\alpha-2)^2-\beta^2\le\frac{d(2-d)}4\le\frac14.
\]
In particular, $c\le d/2$ and $c^2\le c/4\le d/8$. The identity
\begin{equation}\label{eq:4.6}
 V(1+z)-V(1-z)=2z^3\left(\frac{z^2}5-\frac c3\right)
\end{equation}
at $z=1$ gives $V(2)>V(0)$, so $0<u<1$.

We first establish two estimates valid in both cases,
\[
 p(z)\ge1\quad(0\le z\le1),\qquad
 M(z)>dp(z)\quad(-1<z<1).
\]
For the first estimate, $\alpha>3/2$ and $0\le z\le1/2$ give
\[
 p(z)\ge(1+z)\big((1/2-z)^2+3/4\big)=1+z^3 ,
\]
and for $z\ge1/2$ we have $p(z)\ge3(1+z)/4\ge9/8$.

For the second estimate, first take $-1/3\le z\le1$. Then
$p(z)\ge3(1+z)/4\ge1/2$ and $|2c/15+dz/10|\le d/6$.
Completing the square in $p'(z)$ in \eqref{eq:4.4} gives
\[
\begin{aligned}
 M(z)-\frac32dp(z)
 &=\left(\frac{p'(z)}5-\frac{2c}{15}-\frac{dz}{10}\right)p'(z)\\
 &\ge-\frac54\left(\frac{2c}{15}+\frac{dz}{10}\right)^2
 \ge-\frac{5d^2}{144}>-\frac d2p(z).
\end{aligned}
\]
For $-1<z<-1/3$, we have $-dz/2>d/6\ge c/3$ and $-2dz>c$.
Both factors in the product in \eqref{eq:4.4} are then positive.
This proves both estimates.

\emph{If $u\le v$}, then $V(1+u)=V(1-v)\ge V(1-u)$.
By \eqref{eq:4.6}, $u^2\ge5c/3$. Thus $u^2-uv+v^2\ge u^2>c$ and
\[
 p(u)-p(-v)=(u+v)\big(u^2-uv+v^2-c+d(v-u)\big)>0.
\]
Since $2c/3-12v^2/5\le2c/3-12u^2/5<0$, the argument in (ii)
applied to \eqref{eq:4.3} gives $\delta(1+u)>\delta(1-v)$.

\emph{If $u>v$}, the first fraction in \eqref{eq:4.3} may
be smaller at $u$ than at $-v$. To estimate the difference,
use $p(z)\ge1$ on $[v,u]$ and \eqref{eq:4.6} to obtain
\[
\begin{aligned}
 \frac{u^2-v^2}{2}
 &\le\int_v^u zp(z)\dd z=V(1-v)-V(1+v)\\
 &=2v^3\left(\frac c3-\frac{v^2}5\right).
\end{aligned}
\]
The maximum of $4v^2(c/3-v^2/5)$ is $5c^2/9$, attained at
$v^2=5c/6$. Thus $u^2-v^2<vc^2$. Dividing by $u+v>2v$ also
gives $u-v<c^2/2$. Now $M(u)>dp(u)$ and $M(-v)>0$ in
\eqref{eq:4.3} yield
\begin{equation}\label{eq:4.7}
\begin{aligned}
 &p(u)^2\big(\delta(1+u)-\delta(1-v)\big)\\
 &\quad>du-\frac{12}5(u^2-v^2)
 +\left(\frac{2c}3-\frac{12}5v^2\right)
   \left(1-\frac{p(u)^2}{p(-v)^2}\right).
\end{aligned}
\end{equation}
We show that the last product exceeds $-4uc^2$. If
$v^2\le5c/18$, its first factor is nonnegative. Moreover,
$u^2<v^2+vc^2\le5c/18+c/4<c$, so $u^2-uv+v^2<u^2<c$.
Since $v-u<0$, the formula for $p(u)-p(-v)$ above gives
$p(u)<p(-v)$. The product is therefore nonnegative.

If $v^2>5c/18$, the first factor is negative. The product can
then be negative only if $p(-v)>p(u)\ge1$. In this case,
$d(u-v)<c^2\le c/4$ and $u^2-uv+v^2>v^2$, so
\[
\begin{aligned}
 0<p(-v)-p(u)
 &=(u+v)\big(c+d(u-v)-(u^2-uv+v^2)\big)\\
 &<2u(5c/4-v^2).
\end{aligned}
\]
Factoring the difference of squares and using $p(-v)>p(u)\ge1$
now gives
\[
 1-\frac{p(u)^2}{p(-v)^2}
 <2\big(p(-v)-p(u)\big)
 \le4u\left(\frac{5c}4-v^2\right).
\]
Thus the absolute value of the negative product in~\eqref{eq:4.7} is less than
\[
 \frac{48u}{5}v^2\left(\frac{5c}4-v^2\right)
 \le\frac{48u}{5}\left(\frac{5c}8\right)^2<4uc^2.
\]
This proves the claimed lower bound for the product.
Since $u^2-v^2<uc^2$ and $c^2\le d/8$, the right-hand side
of \eqref{eq:4.7} exceeds
\[
 du-\left(\frac{12}{5}+4\right)uc^2>du-7uc^2\ge du/8>0.
\]
This proves \eqref{eq:4.1} and completes the proof.
\end{proof}

\subsection{Counting simple critical periods}\label{sec:classification}

\begin{proof}[Proof of Theorem~\ref{thm:1.2}]
Write $w=1-\alpha$ and $t=\beta^2$. Then
\[
 q=w^2+t,\qquad qA=q+2w,\qquad qB=1+2w,\qquad
 \Delta=10(q+2w)^2-9q(1+2w).
\]
Recall from Section~\ref{sec:3} that $Y=DT'$ either increases
strictly or decreases to a unique minimum and then increases.
When $\Delta>0$, we have $Y(0)>0$. In this case a single
negative value of $T'$ implies that there are two simple
critical periods, while $Y'(0)>0$ rules out critical periods.
We will use these two tests in (iii) and (iv), respectively.

\smallskip\noindent\emph{(i) Monotonicity outside the central region.}
Lemma~\ref{lem:4.1}(i) covers $\alpha\le0$, and parts (ii)
and (iii) of that lemma cover $\alpha\ge5/2$.
For $3/2<\alpha<5/2$, the assumption $(\alpha-2)^2+t\ge1$
is equivalent to $qA\ge0$, so part (ii) applies again.

\smallskip\noindent\emph{(ii) The region with one minimum.}
There is exactly one simple critical period if and only if
$T'<0$ near the center. Sufficiency follows from
Corollary~\ref{cor:3.3}. Necessity follows because $T'>0$ near
the saddle, a simple zero changes sign, and the bound in
Theorem~\ref{thm:1.1} excludes any additional multiple zero.
The critical period is a nondegenerate minimum.

By Lemma~\ref{lem:2.4}, away from $\Delta=0$ this condition
amounts to $\Delta<0$. By \eqref{eq:1.2} this is precisely the
region $53/62<\alpha<3/2$, $\beta_-<|\beta|<\beta_+$.
On $\Delta=0$ the same lemma gives the sign in terms of $A$.
To identify the corresponding boundary arcs, we parametrize
$\Delta=0$ by $A$. The equalities $B=10A^2/9$ and
$B=A-1+1/q$ give
\begin{equation}\label{eq:4.8}
 \frac1q=1-A+\frac{10A^2}9,\qquad
 \alpha=1+\frac{q(1-A)}2,\qquad t=q-(1-\alpha)^2.
\end{equation}
Differentiating $q$ and $\alpha$ along this curve gives
\[
 \frac{\dd q}{\dd A}=q^2\left(1-\frac{20A}{9}\right),\qquad
 \frac{\dd\alpha}{\dd A}
 =\frac{1-A}{2}\frac{\dd q}{\dd A}-\frac q2
 =\frac{5q^2}9 A(A-2).
\]
The sign of $\partial_t\Delta$ distinguishes the two branches.
Differentiating at fixed $\alpha$ and then restricting to
$\Delta=0$ gives
\[
 \partial_t\Delta=20(q+2w)-9(1+2w)
   =20qA-9qB=10qA(2-A)\qquad(\Delta=0).
\]
On the other hand,
\[
 \Delta=10(t-\beta_-^2)(t-\beta_+^2),\qquad
 \left.\partial_t\Delta\right|_{t=\beta_\pm^2}
       =\pm10(\beta_+^2-\beta_-^2).
\]
It follows that $0<A<2$ corresponds to the upper root.
By \eqref{eq:4.8}, as $A$ increases from $0$ to $2$, $\alpha$
decreases strictly from $3/2$ to $53/62$. The two roots coincide
at each endpoint.

The interval $0\le A\le\rho$ therefore traces the upper arc
from $Q$ to $P$, where $\alpha_0\le\alpha\le3/2$.
By Lemma~\ref{lem:2.4}, $T'$ is positive near the center on this
closed arc and negative near the center on the rest of $\Delta=0$.
In particular, $T'''(0)>0$ at $P$ and $Q$, where $A=\rho$ and
$A=0$, respectively. The coincident root at $\alpha=53/62$
has $A=2>\rho$ and belongs to the region with one minimum.
These are exactly the endpoint conventions in (ii).

\smallskip\noindent\emph{(iii) Two simple critical periods below the lower root.}
Since $0<t<\beta_-^2$, we have $\Delta>0$ and
$\alpha\ne1$ (recall that $\beta_-(1)=0$). Thus $T'$ is
positive near both ends. By Lemma~\ref{lem:2.3}, to find a
negative value of $T'$ it suffices to find one level at which
$2sX'(s)-X(s)<0$.

We choose the left turning point $1-v$ with $0<v<1$ and
determine $u>0$ from $s=V(1-v)=V(1+u)$. In the notation of
Section~\ref{sec:monotonicity}, $X=u+v$ and
$X'=1/(up(u))+1/(vp(-v))$. Hence
\[
 2sX'-X=\frac{2s-u^2p(u)}{up(u)}
          +\frac{2s-v^2p(-v)}{vp(-v)} .
\]
Replacing $2s$ by \eqref{eq:4.2} at $z=u$ and $z=-v$,
respectively, gives
\begin{equation}\label{eq:4.9}
\begin{aligned}
 2sX'(s)-X(s)
 &=-\frac{u^2}{p(u)}
      \left(\frac{qA}3-\frac d2u+\frac35u^2\right)\\
 &\quad+\frac{v^2}{p(-v)}
      \left(\frac{qA}3+\frac d2v+\frac35v^2\right).
\end{aligned}
\end{equation}
The choice of $v$ depends on the sign of $A$. At $t=\beta_-^2$
we have $10qA(2-A)=\partial_t\Delta\le0$, so $A\le0$ or $A\ge2$.
As $t$ decreases, $q$ decreases. Thus $A=1+2w/q$ decreases from
a nonpositive value if $\alpha>1$, and increases from a value
at least $2$ if $\alpha<1$.

\emph{For $1<\alpha\le3/2$}, we have $A<0$. Choose
$v^2=-5qA/9$ to cancel $qA/3+3v^2/5$ in the second
parenthesis of \eqref{eq:4.9}. This is possible because
$0<-qA=2(\alpha-1)-q<1$. Then
\[
 V(1+v)-V(1-v)=2v^3\left(\frac{qA}3+\frac{v^2}5\right)
 =-\frac45v^5<0,
\]
so $u>v$. The two parenthesized expressions in \eqref{eq:4.9} reduce to
$3(u^2-v^2)/5-du/2>0$ and $dv/2\le0$, respectively, since
$d=2\alpha-3\le0$. Thus the first term in \eqref{eq:4.9} is
negative and the second is nonpositive, giving $2sX'-X<0$.

\emph{For $53/62\le\alpha<1$}, we have $A>2$, so this
cancellation is impossible. We take $v=1/2$ and estimate the
two terms in \eqref{eq:4.9} separately. Here $0<w\le9/62$,
$q<2w$ and $d=-1-2w$. The first term is negative.
Using $p(-1/2)=(4q-4w+1)/8$, we find that the second term is
\[
 \frac{10q+5w-3}{15(4q-4w+1)}<\frac1{36}.
\]
Indeed, $4q-4w+1=(1-2w)^2+4t>0$, and the inequality reduces to
$100q+80w<41$, since $100q+80w<280w\le280\cdot9/62<41$.

If $10q+5w\le3$, the second term is nonpositive, as required.
Otherwise we show that the magnitude of the first term exceeds
$1/36$. Since $w\le9/62<1/5$, we have $q>(3-5w)/10>w$ and
$40q-55w+7>7-15w>0$. Thus
\[
 V(1/2)-V(5/4)=\frac{3(40q-55w+7)}{2560}>0,
\]
so the identity $V(1+u)=V(1/2)$ and monotonicity on the right
give $u>1/4$. As $A>2$ and $d<0$, we have
$p(u)>q(1+2u)>3q/2$. The identity
\[
 3u\left(\frac{qA}3-\frac d2u+\frac35u^2\right)
 -(p(u)-q)=-\frac d2u^2+\frac45u^3>0
\]
therefore bounds the magnitude of the first term from below by
\[
 \frac u3\left(1-\frac q{p(u)}\right)
 >\frac1{12}\left(1-\frac23\right)=\frac1{36}.
\]
The sum in \eqref{eq:4.9} is therefore negative in both cases.
Lemma~\ref{lem:2.3} and Theorem~\ref{thm:1.1} now give (iii).

\smallskip\noindent\emph{(iv) Monotonicity for large $t$ and above the upper root.}
Lemma~\ref{lem:4.1}(ii) and (iv) cover $3/2<\alpha<5/2$
and $t\ge3/4$. For $0<\alpha\le3/2$ we study how the initial
slope of $Y$ varies with $t$. Since $D'(0)=-2a$, we have
$Y'(0)=D(0)T''(0)-2aT'(0)$. Removing the positive factor
$\pi/q^{7/2}$ in \eqref{eq:2.4} gives
\begin{equation}\label{eq:4.10}
 L(w,t)=\frac{q^{7/2}}{\pi}(DT')'(0)
       =30qa_5D(0)-\frac{a\Delta}{3}.
\end{equation}
If $\Delta>0$ and $L>0$, then both $Y(0)$ and $Y'(0)$ are
positive. By the proof of Theorem~\ref{thm:1.1}, at any zero
of $Y'$ the sign changes from negative to positive. Hence $Y'$
cannot have a first zero, and $Y$ stays positive.
We will use the two estimates proved in Section~\ref{sec:slope},
\[
 \partial_t L(w,t)>0\quad(-1/2\le w<1,\ t\ge3/5),\qquad
 L(w,3/4)>0\quad(-1/2<w<1).
\]

To apply these estimates we need bounds on $\alpha_0$.
The cubic defining $\rho$ is negative at $5/4$ and positive at
$14/11$, so $5/4<\rho<14/11$. On this interval $1-A+10A^2/9$
is increasing. By \eqref{eq:4.8}, at $A=\rho$ we have
$1/2<q<7/10$, whence
\[
 \frac1{16}<1-\alpha_0=\frac{q(\rho-1)}2<\frac1{10}.
\]

\emph{For $\alpha_0\le\alpha\le3/2$}, we start at $t=\beta_+^2$.
This value exceeds $3/5$. Indeed, $\beta_+^2$ in
\eqref{eq:1.2} is concave on $[9/10,3/2]$, with endpoint values
$(33+6\sqrt{21})/100$ and $3/4$, both greater than $3/5$.
At $t=\beta_+^2$, part (ii) and Lemma~\ref{lem:2.4}
give $T'(0)=0$ and $T'>0$ near the center. Hence $T'>0$
throughout the annulus by Corollary~\ref{cor:3.3}.
Since $Y(0)=0$ and $Y(h)>0$ for small $h>0$, the right derivative
$Y'(0)$ is nonnegative. This gives $L(w,\beta_+^2)\ge0$.
Because $\partial_tL>0$ for $t\ge3/5$, we have $L(w,t)>0$
for all $t>\beta_+^2$. In this range $\Delta>0$ as well, as required.

\emph{For $0<\alpha<\alpha_0$}, we have $w>1/16$.
This time we start at $t=3/4$, where
\begin{equation}\label{eq:4.11}
 \Delta=\frac{(2w+1)(40w^3+68w^2+150w-9)}8>0,\qquad
 \partial_t\Delta=2(2w+1)(5w+3)>0 .
\end{equation}
Indeed, the cubic in \eqref{eq:4.11} is positive at $w=1/16$
and increasing for $w>0$. Since $\partial_t^2\Delta=20$,
both $\Delta$ and $\partial_t\Delta$ stay positive for $t\ge3/4$.
The estimates for $L$ give $L(w,3/4)>0$ and $\partial_tL>0$
on this range. Hence $\Delta$ and $L$ are positive, which
completes the proof of (iv).
\end{proof}

\subsection{The initial slope of the weighted derivative}\label{sec:slope}
It remains to verify the two estimates following \eqref{eq:4.10}.
We first show that $L$ is a polynomial, then choose coordinates
in which the signs follow from its coefficients.

\smallskip\noindent\textit{Cancellation of denominators.}
For $z=-w+i\beta$, we have $1+z=\alpha+i\beta$,
$z^2+2wz+q=0$ and $|z|^2=q$. Thus
\[
\begin{aligned}
 60V(1+z)
 &=30qz^2+20(q+2w)z^3+15(1+2w)z^4+12z^5\\
 &=-z^3\big(20w-8q+(15-6w)z\big),
\end{aligned}
\]
where we used $qz^2=-2wz^3-z^4$ and $z^5=-2wz^4-qz^3$.
Taking the real part and the squared modulus, respectively, gives
\[
\begin{aligned}
 60a&=-15(1-2w)t^2+10w^2(3-2w)t+w^4(5-2w),\\
 3600D(0)&=q^3\big(64q^2+(225-260w-60w^2)q+240w^3-200w^2\big).
\end{aligned}
\]
The factor $q^3$ in $D(0)$ cancels the denominator of $qa_5$
in \eqref{eq:4.10}. Indeed, the formula for $a_5$ in the
proof of Lemma~\ref{lem:2.4} gives
\[
\begin{aligned}
 4320q^4a_5={}&1540(q+2w)^4-3780q(q+2w)^2(1+2w)
 \\
 &+2016q^2(q+2w)+945q^2(1+2w)^2 .
\end{aligned}
\]
The degrees of $q^4a_5$ in $w$ and $t$ are at most $8$ and $4$,
respectively. The corresponding bounds are $4$ and $2$ for
$D(0)/q^3$, and $9$ and $4$ for $a\Delta$. Hence $L$ has degree
at most $12$ in $w$ and $6$ in $t$.

\smallskip\noindent\textit{Signs of the coefficients.}
To cover $-1/2\le w<1$ by a single nonnegative variable, define
\[
 P(r,t)=(1+r)^{12}L\left(\frac{2r-1}{2(1+r)},t\right),
 \qquad r\ge0 .
\]
As $r$ ranges over $[0,\infty)$, $w$ ranges over $[-1/2,1)$.
We need $P(r,3/4)>0$ for $r>0$, with $P(0,3/4)=0$.
For the derivative we include $r=0$ and write
$t=3/5+\tau$. Then
\[
 \partial_t P(r,3/5+\tau)=(1+r)^{12}\partial_t L(w,3/5+\tau),
 \qquad \tau\ge0.
\]
A monomial $w^kt^j$ of $L$ becomes
$2^{-k}(2r-1)^k(1+r)^{12-k}t^j$ in $P$, with the same
coefficient. For $P(r,3/4)$ we replace $t^j$ by $(3/4)^j$.
For $\partial_t P(r,3/5+\tau)$ we discard the terms with $j=0$
and replace $t^j$ by $j(3/5+\tau)^{j-1}$ for $j\ge1$.
The binomial formula then gives the minimum coefficients below.
\[
\begin{array}{@{}llll@{}}
\toprule
 \text{Polynomial}&\text{Monomial}&\text{Index range}&\text{Minimum}\\
\midrule
 P(r,3/4)&r^i&1\le i\le12&14607/65536\\
 \partial_t P(r,3/5+\tau)&r^i\tau^j&0\le i\le12,\ 0\le j\le5
   &14341041/64000000\\
\bottomrule
\end{array}
\]
By the degree bounds, the only omitted coefficient is the zero
constant term of $P(r,3/4)$. The first row proves positivity
for $r>0$. The second includes the constant term, so the
derivative is positive for all $r,\tau\ge0$, including the
boundary. This proves both estimates. The script
\texttt{lemma32.py} also checks the two minima by exact rational
arithmetic.

\section{The curves of double critical periods}\label{sec:5}

Let $\Gamma$ be the set of parameters $(\alpha,\beta)$ with
$\beta>0$ for which $T'$ has a double zero $h_*\in(0,h_s)$.
To prove Theorem~\ref{thm:1.3}, we first show that $\Gamma$ is
locally an analytic arc. We then locate its possible endpoints
and rule out closed components. The main distinction is between
the ends at $P,Q$, where $h_*$ approaches the center level, and
those on $\beta=0$, where $h_*$ approaches the outer boundary.

\subsection{Local structure in the upper half-plane}\label{sec:local}

Theorems~\ref{thm:1.1} and~\ref{thm:1.2} and
Corollary~\ref{cor:3.3} confine $\Gamma$ to two disjoint rectangles,
\[
 \Gamma\subset \big((0,\alpha_0)\cup(3/2,5/2)\big)
                     \times(0,\sqrt3/2),\qquad \Delta>0\text{ on }\Gamma.
\]
At each point of $\Gamma$, the double zero is unique and $T'>0$
elsewhere on the annulus. In particular, $T$ is strictly increasing.

In $\{\Delta>0,\ \beta>0\}\setminus\Gamma$ the number of critical
periods is locally constant. Indeed, writing $h=\xi h_s$ fixes
the energy interval at $0<\xi<1$. By \eqref{eq:2.4} and
\eqref{eq:2.7}, $T'$ remains positive near both endpoints under
small parameter changes. Each zero is simple and persists uniquely
by the implicit function theorem. Outside small neighborhoods of
the endpoints and the zeros, $|T'|$ has a positive minimum on a
compact set, so no additional zeros can appear.

\begin{lemma}\label{lem:5.1}
Every vertical line with $\alpha\in(0,\alpha_0)\cup(3/2,5/2)$
meets $\Gamma$. For $53/62\le\alpha<\alpha_0$ there is an
intersection above $\beta_+$.
\end{lemma}

\begin{proof}
Fix $\alpha$ in the stated range. At $\beta=\sqrt3/2$ we have
$T'>0$ by Theorem~\ref{thm:1.2}(iv). We seek a lower value of
$\beta$ with two simple critical periods such that $\Delta>0$
on the entire vertical segment between these two values.

If $\alpha<53/62$ or $\alpha>3/2$, the discriminant of $\Delta$
as a quadratic in $\beta^2$ is negative. Thus $\Delta>0$ throughout,
and Theorem~\ref{thm:1.1} gives two simple zeros for small $\beta>0$.

If $53/62\le\alpha<\alpha_0$, then $T'(0)=0$ and $T''(0)<0$
at $\beta=\beta_+$. Choose a small positive energy at which
$T'<0$. This strict inequality persists at the same energy for
$\beta$ slightly above $\beta_+$. Since $\Delta>0$ there, $T'$
is positive near both ends of the annulus and hence has two
simple zeros. By \eqref{eq:4.11}, $t=3/4$ lies to the right of
both roots of $\Delta$ in $t=\beta^2$. We can therefore choose
$\beta$ between $\beta_+$ and $\sqrt3/2$, as required.

In either case the count changes along the segment. Local
constancy off $\Gamma$ forces an intersection.
\end{proof}

The next lemma shows how the two zeros of $T'$ coalesce.
We will also use the direction of parameter variation found in
its proof to rule out closed components of $\Gamma$.

\begin{lemma}\label{lem:5.2}
At each point of $\Gamma$,
\begin{equation}\label{eq:5.1}
 \big(\partial_\alpha T'(h_*),\partial_\beta T'(h_*)\big)
 \ne(0,0).
\end{equation}
Locally $\Gamma$ is a regular analytic arc separating parameters
with two simple critical periods from those with none.
\end{lemma}

\begin{proof}
Fix a point of $\Gamma$ and write $l=x_-(h_*)$, $r=x_+(h_*)$.
We will express a linear combination of the two derivatives
in \eqref{eq:5.1} as a strictly positive integral.

\smallskip\noindent\emph{A positive second derivative.}
Orient the ovals by the flow and define
\[
 W(x)=(x-l)^2(x-r)^2,\qquad
 F(h)=\oint_{\gamma_h} W(x)\frac{\dd x}{y}.
\]
The double zeros of $W$ at $l,r$ ensure that the integral
representing $F''(h_*)$ converges. To see this, keep $l,r$ and
the parameters fixed as $h$ varies near $h_*$. As in the
factorization following \eqref{eq:2.1}, write
\[
 h_*-V(x)=(x-l)(r-x)B(x).
\]
Here $B$ is analytic and positive in a neighborhood of $[l,r]$.
Thus $W=(h_*-V)^2/B^2$. On $\gamma_h$ we have
$h_*-V=y^2/2-(h-h_*)$, so
\[
\begin{aligned}
 F(h)={}&(h-h_*)^2\oint_{\gamma_h}\frac{\dd x}{B(x)^2y}
 -(h-h_*)\oint_{\gamma_h}\frac{y\dd x}{B(x)^2}\\
 &+\frac14\oint_{\gamma_h}\frac{y^3\dd x}{B(x)^2}.
\end{aligned}
\]
All three integrals are analytic in $h$ by the change of
variables following \eqref{eq:2.1}. Differentiating the second
integral gives the first, and differentiating the third gives
three times the second. Indeed, $\partial_h y=1/y$ on each
half of the oval, the factors $y$ and $y^3$ vanish at the moving
endpoints, and the resulting singularities are integrable.
In $F''(h_*)$ the first two terms contribute twice the first
integral with opposite signs. Their cancellation leaves
\[
 F''(h_*)=\frac34\oint_{\gamma_{h_*}}\frac{\dd x}{B(x)^2y}
   =\frac{3\sqrt2}{4}\int_l^r
      \frac{(x-l)^2(x-r)^2}{(h_*-V(x))^{5/2}}\dd x>0.
\]
The last integrand is positive on $(l,r)$ and has only an
inverse square root singularity at each end.

\smallskip\noindent\emph{The parameter derivatives.}
To evaluate $F''(h_*)$ a second way, we expand $W$ in the basis
\begin{equation}\label{eq:5.2}
 1,\quad V,\quad f,\quad xf,\quad
 \partial_\alpha V,\quad\partial_\beta V
\end{equation}
of the polynomials of degree at most five.
To verify linear independence, differentiate a vanishing linear
combination with respect to $x$. Evaluation at the simple zeros
$0$ and $1$ of $f$ first eliminates the coefficient of $f$ and
then that of $xf$. Dividing the remaining identity by $x(x-1)$
gives a linear combination of $(x-\alpha)^2+\beta^2$,
$-2(x-\alpha)$ and $2\beta$. These polynomials are independent
because $\beta>0$. The original identity now shows that the
constant coefficient also vanishes.

We thus have a unique expansion
\[
 W=c_0+c_1V+(c_2x+c_3)f
             -C_1\partial_\alpha V-C_2\partial_\beta V .
\]
Its coefficients remain fixed when differentiating in $h$.
For the action $S(h)=\oint_{\gamma_h} y\dd x$ we have
\[
 S'(h)=T(h),\qquad
 \partial_\theta S(h)=-\oint_{\gamma_h}
           \partial_\theta V(x)\frac{\dd x}{y},
 \qquad \theta=\alpha,\beta .
\]
Here and below we take parameter derivatives of $S$ and $T$
at fixed energy unless otherwise specified. The identities
follow by differentiating $y^2/2=h-V(x)$ on each half of the
oval. Again the endpoint terms vanish. Since
$f(x)\dd x/y=-\dd y$, integration by parts gives
\[
 \oint_{\gamma_h}(c_2x+c_3)f(x)\frac{\dd x}{y}=c_2 S(h).
\]
Substituting the expansion of $W$ into $F$ and using $V=h-y^2/2$
yields
\[
 F(h)=(c_0+c_1h)T(h)+(c_2-c_1/2)S(h)
       +C_1\partial_\alpha S(h)+C_2\partial_\beta S(h).
\]
Differentiate twice in $h$. At $h_*$ the first two contributions
vanish because $T'(h_*)=T''(h_*)=0$ and $S'=T$. Joint analyticity
allows us to interchange energy and parameter derivatives, giving
\[
 C_1\partial_\alpha T'(h_*)+C_2\partial_\beta T'(h_*)
      =F''(h_*)>0 ,
\]
which proves \eqref{eq:5.1}.

\smallskip\noindent\emph{The local arc.}
Since $T'''(h_*)>0$, the implicit function theorem applied to
$T''=0$ gives an analytic function $h_c(\alpha,\beta)$ locating
the nearby minimum of $T'$. The value at this minimum satisfies
\[
 \partial_\theta\big[T'(h_c(\alpha,\beta),\alpha,\beta)\big]
 =(\partial_\theta T')(h_c)+T''(h_c)\,\partial_\theta h_c
 =(\partial_\theta T')(h_c).
\]
By \eqref{eq:5.1} this value vanishes on a regular analytic arc
and changes sign across it. On a small interval about $h_*$,
$T'$ remains strictly convex and positive at both endpoints.
A negative minimum gives two simple zeros, a zero minimum gives
a double zero, and a positive minimum gives none. Outside that
interval positivity persists by compactness and
\eqref{eq:2.4}, \eqref{eq:2.7}.
\end{proof}

\begin{lemma}\label{lem:5.3}
Exactly one branch of $\Gamma$ ends at each of $P,Q$, tangent
to $\Delta=0$. It lies in $\alpha<\alpha_0$ near $P$ and in
$\beta<\sqrt3/2$ near $Q$.
\end{lemma}

\begin{proof}
At each endpoint $T'(0)=T''(0)=0$, $c=T'''(0)>0$, and $T'>0$
in the open annulus. As parameters on $\Gamma$ approach that
endpoint, \eqref{eq:2.7} excludes a limit at the saddle and
compactness excludes any interior limit. Hence $h_*\to0$.

We use the two center derivatives $a=T'(0)$ and $b=T''(0)$
as local analytic coordinates. Indeed, $a$ is a positive multiple
of $\Delta$, with $\partial_\beta\Delta(P)>0$ and
$\partial_\alpha\Delta(Q)=18$. Along $a=0$, formula
\eqref{eq:2.5} shows that $b$ has a simple zero at each endpoint.
It increases with $\alpha$ at $P$ and with $\beta$ at $Q$, since
\eqref{eq:4.8} gives $\dd\alpha/\dd A<0$ at $A=\rho$ and
$\dd(\beta^2)/\dd A=1$ at $A=0$. Thus $\mathrm da\ne0$ and
$\mathrm db$ is nonzero on the tangent to $a=0$, proving
independence of the two differentials.

We can now use the energy $h$ to parametrize the branch.
At $h=0$ the Jacobian of $(T'(h),T''(h))$ with respect to
$(a,b)$ is the identity. The implicit function theorem therefore
gives a unique solution $(a(h),b(h))$ of $T'(h)=T''(h)=0$
with both entries $O(h)$. Along this solution the third
derivative at the center is $c+O(h)$. Taylor expansion yields
\[
 0=b+ch+O(h^2),\qquad 0=a+bh+\tfrac12ch^2+O(h^3).
\]
Substituting the first relation into the second gives
\begin{equation}\label{eq:5.3}
 a=\tfrac12 c h^2+O(h^3),\qquad b=-ch+O(h^2).
\end{equation}
The unique branch with $h>0$ is tangent to $a=0$ in the
direction of decreasing $b$. This gives the stated side of
each endpoint.
\end{proof}

\subsection{Limit points and exclusion of closed components}\label{sec:continuation}

\emph{Possible endpoints.}
We show that a limit point of $\Gamma$ outside $\Gamma$ must be
one of $P,Q,(0,0),(5/2,0)$. Take a convergent sequence in
$\Gamma$ and pass to a subsequence for which $h_*$ converges.
If the limiting $\beta$ is positive, \eqref{eq:2.7} excludes the
homoclinic level. An interior limit gives another double zero
and hence a point of $\Gamma$. A zero limit forces
$T'(0)=T''(0)=0$, giving $P$ or $Q$ by
\eqref{eq:2.4}--\eqref{eq:2.5}.

Suppose now that $\beta\to0$ and $\alpha\to a\in(0,5/2)$.
The two rectangles containing $\Gamma$ exclude $a=1$. Choose
$V(a)<h_1<V(0)$ at $(a,0)$. The sharpness argument in
Theorem~\ref{thm:1.1} applies uniformly near $(a,0)$, so
$T(V(\alpha))\to\infty$ while $T(h_1)$ remains bounded.
Since $V(\alpha)<h_1$ along the sequence for all sufficiently
large indices, this contradicts strict increase of $T$ on
$\Gamma$.

\smallskip\noindent\emph{The limiting ovals on the horizontal axis.}
At both remaining points, $(0,0)$ and $(5/2,0)$, the center is
nondegenerate and $\Delta>0$. To locate the limiting energy,
we show that $\delta'>0$ throughout the projection of the
limiting annulus. For $\beta=0$ and $\alpha=a$, the substitution
$\xi=1+t(x-1)$ gives
\[
 \frac{V(x)}{f(x)^2}=\int_0^1
   \frac{t\xi(\xi-a)^2}{x^2(x-a)^4}\dd t .
\]
For $a=0$, expanding $\xi^3$ gives a positive combination of
inverse powers of $x$. For $a=5/2$, expand
$\xi=(1-t)+tx$ and $a-\xi=(1-t)(a-1)+t(a-x)$.
The result is a positive combination of $x^{-i}(a-x)^{-j}$
with $i,j>0$, each strictly log-convex on $(0,a)$.
In either case the second derivative of $V/f^2$ is strictly
positive. Hence $\delta(x_+)>\delta(x_-)$ at each interior
level, and \eqref{eq:2.2} gives $T'>0$.

An interior limit of $h_*$ is now impossible by the analytic
dependence established after \eqref{eq:2.1}. A zero limit is also
impossible by $\Delta>0$ and \eqref{eq:2.4}. Therefore
$h_s-h_*\to0$ at both endpoints. There $V-h_s$ equals
$x^4(4x-5)/20$ and $x^2(2x-5)^3/40$, respectively.
Consequently $l=x_-(h_*)$ and $r=x_+(h_*)$ satisfy
\begin{equation}\label{eq:5.4}
 l\to0,\qquad r\to5/4\text{ at }(0,0),\qquad
 r\to5/2\text{ at }(5/2,0).
\end{equation}

\smallskip\noindent\emph{A transverse vector field.}
To exclude closed components, we return to the polynomial $W$
in Lemma~\ref{lem:5.2}. Its coefficients $C_1,C_2$ define a
vector transverse to $\Gamma$. We will show that the vector
remains nonzero as the energy varies throughout the annulus.
This will allow us to compare its winding number on a closed
component with that of a field defined on the enclosed disk.

For each $h\in(0,h_s)$ choose $l=x_-(h)$ and $r=x_+(h)$ anew.
Expanding $W=(x-l)^2(x-r)^2$ in the basis \eqref{eq:5.2} gives
\[
 W=c_0+c_1V+(c_2x+c_3)f
                    -C_1\partial_\alpha V-C_2\partial_\beta V .
\]
The coefficients depend continuously on $h,\alpha,\beta$
because the turning points are simple and the basis remains
linearly independent. At $h=h_*$ on $\Gamma$ the two expressions
for $F''(h_*)$ in Lemma~\ref{lem:5.2} give
\begin{equation}\label{eq:5.5}
 C_1\partial_\alpha T'(h_*)+C_2\partial_\beta T'(h_*)
 =\frac{3\sqrt2}{4}\int_l^r
       \frac{(x-l)^2(x-r)^2}{(h_*-V(x))^{5/2}}\dd x>0 .
\end{equation}

For the endpoint estimates below we also need an explicit
formula for the field. Differentiate the expansion of $W$
in $x$ and evaluate at $0,1,z=\alpha+i\beta$.
The first two evaluations give $c_3=-W'(0)/|z|^2$ and
$c_2+c_3=W'(1)/q$. At $z$ we have
$\partial_\alpha f(z)=-f'(z)$ and $\partial_\beta f(z)=-i f'(z)$,
where the parameter derivatives are taken before setting $x=z$.
Thus $W'(z)/f'(z)=c_2z+c_3+C_1+iC_2$. Eliminating $c_2,c_3$
and using $f'(z)=2i\beta z(z-1)$ gives
\begin{equation}\label{eq:5.6}
 C_1+iC_2=\frac{(1-z)W'(0)}{|z|^2}-\frac{zW'(1)}q
                     +\frac{W'(z)}{2i\beta z(z-1)} .
\end{equation}

\smallskip\noindent\emph{Nonvanishing for every regular oval.}
Suppose $(C_1,C_2)=(0,0)$ for some $h$. Then $W$ belongs to
the span of $1,V,f,xf$. Map $l,r$ affinely to $-1,1$, in that
order. This preserves the span condition, since $W$ changes
by a nonzero constant factor and a linear multiple of $f$
remains a linear multiple of the transformed force.
For this argument only, let $V$ and $f=V'$ denote the potential
and force in the new coordinate. Write
\[
 V-h=(x^2-1)(ax^3+bx^2+cx+d),\qquad a>0.
\]
The cubic factor is positive on $(-1,1)$ because $V<h$ there,
and positive at both endpoints because the roots are simple.

If the coefficient of $xf$ were zero, comparison in degree five
would eliminate $V$ as well. A linear combination of $1$ and
$f$ would then vanish at both endpoints. Since $f(-1)<0<f(1)$,
both coefficients would vanish, contrary to $W\ne0$.
We may therefore divide by the coefficient of $xf$. Comparing
terms of degree five gives
\[
 (x-w)f-5(V-h)=\mathrm{const.}+\lambda(x^2-1)^2.
\]
Evaluation at the endpoints gives $(1-w)f(1)=(-1-w)f(-1)$,
so $|w|<1$. The odd coefficients of degrees three and one
vanish, and the quadratic coefficient is minus twice the
quartic coefficient. These relations give
\[
 c=a-2bw,\qquad w(d-b)=2c,\qquad
 3(b-d)+3(a-c)w=2b+10aw.
\]
If $w=0$, the first two equations give $c=a$ and $c=0$,
contrary to $a>0$. Solving for $b,c,d$ yields
\[
 (b,c,d)=\frac{a}{w(5+3w^2)}
       \big(3+5w^2,-w(1+7w^2),1-9w^2\big).
\]
The values of the cubic at $\pm1$ sum to $2(b+d)>0$.
Since $b+d=4a(1-w^2)/(w(5+3w^2))$ and $|w|<1$, we have
$w>0$. Consequently $f(0)=-c>0$ and
\[
 f(1/2)=\frac{a(7w^3-184w^2-31w-8)}{16w(5+3w^2)}<0.
\]
Together with $f(-1)<0<f(1)$, these signs give a zero of $f$
in each of $(-1,0)$, $(0,1/2)$ and $(1/2,1)$. This contradicts
the uniqueness of the equilibrium between the turning points.

\smallskip\noindent\emph{Exclusion of closed components.}
Suppose that $\Gamma$ has a simple closed component and orient
it counterclockwise. The double zero $h_*$ varies analytically
along this curve because the local solutions of $T''=0$ in
Lemma~\ref{lem:5.2} agree there by uniqueness. Differentiating
$T'(h_*,\alpha,\beta)=0$ along the curve and using $T''(h_*)=0$
gives
\[
 \partial_\alpha T'(h_*)\,\dot\alpha+
 \partial_\beta T'(h_*)\,\dot\beta=0 .
\]
Thus the nonzero gradient in \eqref{eq:5.1} is normal to the
curve. By \eqref{eq:5.5} it has positive scalar product with
$(C_1,C_2)$, so straight-line interpolation between the two
fields avoids zero. The turning tangent theorem for simple
closed curves gives winding number one for either continuous
unit normal, and hence for $(C_1,C_2)$.

Now evaluate this field at energy $(1-t)h_*+th_s/2$ for
$0\le t\le1$. The energy stays in the open annulus, so the
field never vanishes during the deformation. At $t=1$ the
choice $h=h_s/2$ defines a continuous nonzero field on the
entire enclosed disk, which lies in $\beta>0$. Its winding
number on the boundary must therefore be zero, contradicting
homotopy invariance.

\subsection{The branch at \texorpdfstring{$(0,0)$}{(0,0)}}\label{sec:origin}
We show that each vertical line with $\alpha>0$ sufficiently small
meets $\Gamma$ exactly once. The key is to prove that
$\partial_\beta T'(h_*)>0$ at every such intersection. Indeed, by
Lemma~\ref{lem:5.2}, increasing $\beta$ then removes two simple
critical periods at each crossing. To determine the sign, we
estimate the derivative along the ray $\beta=k\alpha$ and use
\eqref{eq:5.5} to recover the derivative in the vertical direction.
Throughout the argument $c,C$ denote uniform positive constants
that may change from line to line.

\smallskip\noindent\textit{Location of the left turning point.}
We first show that on $\Gamma$ near $(0,0)$,
\begin{equation}\label{eq:5.7}
 l<\alpha,\qquad c\alpha\le\beta<\alpha .
\end{equation}
Fix a small $\varepsilon>0$. By \eqref{eq:5.4}, $l<\varepsilon$
near the origin. If $l\ge\alpha$ or $\beta\ge\alpha$, then
on $[l,\varepsilon]$
\[
 -f'=(1-2x)((x-\alpha)^2+\beta^2)+2x(1-x)(x-\alpha)>0.
\]
For $x\ge\alpha$ both terms are nonnegative and the first is
positive. For $x<\alpha$ we must have $\beta\ge\alpha$, and
$2x(\alpha-x)\le\alpha^2/2<(1-2\alpha)\alpha^2$ for small $\alpha$.
As $f<0$ and $f'<0$, we have
$\delta=1/f-2Vf'/f^3\le1/f\le-c/\varepsilon^3$ for
$\alpha,\beta<\varepsilon$. At the paired points near $5/4$,
$\delta$ stays bounded. Thus $\delta(x_+)>\delta(x_-)$ for
$l\le x_-\le\varepsilon$. For $x_-\ge\varepsilon$ the same
comparison follows by compactness from the strict positivity
of $\delta'$ at the limiting parameter, including at the center.
Since $x_-(s)>l$ for $0<s<h_*$, we would have $K(s)>0$
throughout the integral in \eqref{eq:2.2} at $h_*$, contradicting
$T'(h_*)=0$. This proves $l<\alpha$ and $\beta<\alpha$.

\smallskip\noindent\textit{A lower bound for the slope of the ray.}
Write $k=\beta/\alpha$. To show that $k$ stays away from zero,
we compare the periods at the two levels with left turning points
$\alpha$ and $\alpha/2$. The change of variable $x=\alpha z$ gives
\[
 U(z)=\frac{h_s-V(\alpha z)}{\alpha^4}
    =\int_0^z t(1-\alpha t)((t-1)^2+k^2)\dd t .
\]
For bounded positive $s=(h_s-h)/\alpha^4$, split the period
integral at $\varepsilon$ and rescale the left part to obtain
\[
 \widetilde{T}(s,\alpha,k)=\alpha T(h_s-\alpha^4s)
   =\sqrt2\int_{U^{-1}(s)}^{\varepsilon/\alpha}
       \frac{\dd z}{\sqrt{U(z)-s}}+\alpha B(h,\alpha,k),
\]
where $B$ is analytic near the limiting energy and parameters
because the right turning point is simple. Here $U^{-1}$ denotes
the inverse on $[0,\varepsilon/\alpha]$.

Suppose $k\to0$ along a sequence in $\Gamma$ approaching $(0,0)$.
At $s=U(1)$ the integral is at least $c/\sqrt k$, since
$U(z)-U(1)\le Ck^2(z-1)$ on $[1,1+k]$. At $s=U(1/2)$ it stays
bounded. In fact, on $1/2<z\le2$ the average of $t(t-1)^2$ over
$[1/2,z]$ has a positive lower bound, so
$U(z)-U(1/2)\ge c(z-1/2)$. For $2\le z\le\varepsilon/\alpha$,
integration over $[3z/4,z]$ gives $U(z)-U(1/2)\ge cz^4$.
Hence $\alpha T(V(\alpha))>\alpha T(V(\alpha/2))$ for small $k$.
But $V(\alpha)<V(\alpha/2)$, contradicting the strict increase
of $T$ on $\Gamma$. This proves \eqref{eq:5.7}.

\smallskip\noindent\textit{Differentiation along a ray.}
At $h_*$ the scaled energy satisfies
$s=U(l/\alpha)\le U(1)$ by \eqref{eq:5.7}. We claim that
$\widetilde{T}_{s\alpha}=O(1)$ at fixed $k$. Split the integral
at $z=4$. For $4\le z\le\varepsilon/\alpha$,
$U-s\ge cz^4$ and $|\partial_\alpha U|\le Cz^5$. Thus the
first derivative in $s$ and the mixed derivative in $s,\alpha$
of the integrand are $O(z^{-6})$ and $O(z^{-5})$, respectively.
The moving endpoint contributes $O(\alpha^4)$
to $\widetilde{T}_{s\alpha}$, since
$(\varepsilon/\alpha)^{-6}\varepsilon/\alpha^2=O(\alpha^4)$.
Both derivatives of the tail are therefore uniformly bounded.

For the part below $z=4$ we first exclude $s\to0$. The expansion
$U(z)=(1+k^2)z^2/2+O(z^3)$ is uniform for $c\le k\le1$.
Away from $z=0$ the derivative of the integral with respect to $s$
is bounded for small $s$. Thus \eqref{eq:saddle} gives
\[
 \widetilde{T}_s=-\frac{1}{s\sqrt{1+k^2}}+O(1+|\log s|)
 \quad\text{as }s\to0^+ .
\]
At $h_*$, however, $\widetilde{T}_s=-\alpha^5T'(h_*)=0$.
It follows that $s\ge c>0$. Hence $U^{-1}(s)$ stays away from zero,
and $U'(z)=z(1-\alpha z)((z-1)^2+k^2)$ has a uniform positive lower
bound between $U^{-1}(s)$ and $4$. The substitution
$t=\sqrt{U(z)-s}$ gives
\[
 \int_{U^{-1}(s)}^4\frac{\dd z}{\sqrt{U(z)-s}}
 =2\int_0^{\sqrt{U(4)-s}}
       \frac{\dd t}{U'(U^{-1}(s+t^2))}.
\]
The integrand and the upper limit have uniformly bounded derivatives
through order two on this compact range. Since $\alpha B$ also has
bounded mixed derivative after substituting $h=h_s-\alpha^4s$,
the claim follows.

Varying $\alpha$ at fixed $s,k$ changes both the energy
$h=h_s-\alpha^4s$ and the parameter $\beta=k\alpha$.
The chain rule gives
\[
\begin{aligned}
 \partial_\alpha T'+k\partial_\beta T'+T''\frac{\dd h}{\dd\alpha}
 &=\frac{\dd}{\dd\alpha}(-\alpha^{-5}\widetilde{T}_s)\\
 &=5\alpha^{-6}\widetilde{T}_s-\alpha^{-5}\widetilde{T}_{s\alpha}.
\end{aligned}
\]
At the double zero $T''(h_*)=\widetilde{T}_s=0$, which proves
\begin{equation}\label{eq:5.8}
 \partial_\alpha T'(h_*)+k\partial_\beta T'(h_*)=O(\alpha^{-5}).
\end{equation}

\smallskip\noindent\textit{The vertical derivative.}
To isolate $\partial_\beta T'(h_*)$, write the left-hand side
of \eqref{eq:5.5} as
\[
 C_1\big(\partial_\alpha T'(h_*)+k\partial_\beta T'(h_*)\big)
  +(C_2-kC_1)\partial_\beta T'(h_*).
\]
We estimate the two coefficients using \eqref{eq:5.6}.
Let $\lambda=l/\alpha\in(0,1)$. Since $W'(0)=-2lr(l+r)$ and
$W'(z)=2r^2(z-l)+O(\alpha^2)$ at $z=\alpha(1+ik)$, the last
term of \eqref{eq:5.6} is
\[
 \frac{W'(z)}{2i\beta z(z-1)}
  =\frac{ir^2}{k\alpha}\left(1-\frac{\lambda}{1+ik}\right)+O(1).
\]
The first term of \eqref{eq:5.6} contributes $-2r^2\lambda/(\alpha(1+k^2))+O(1)$,
and the second is bounded. Taking real and imaginary parts gives
\[
 C_1=-\frac{3r^2\lambda}{\alpha(1+k^2)}+O(1),\qquad
 C_2=\frac{r^2}{k\alpha}\left(1-\frac{\lambda}{1+k^2}\right)+O(1).
\]
Since $1-\lambda/(1+k^2)\ge k^2/(1+k^2)$ and $k$ stays
away from zero, we obtain $c/\alpha\le C_2-kC_1\le C/\alpha$.
Also $C_1=O(\alpha^{-1})$, so the first term in the decomposition
above is $O(\alpha^{-6})$ by \eqref{eq:5.8}.

The right-hand side of \eqref{eq:5.5} grows faster than this term.
Indeed, on $[2\alpha,3\alpha]\subset(l,r)$ we have $x-l\ge\alpha$,
$r-x$ bounded away from zero and
$0<h_*-V(x)=\alpha^4(U(x/\alpha)-s)\le C\alpha^4$.
Restricting the integral to this interval of length $\alpha$ gives
\[
 \frac{3\sqrt2}{4}\int_l^r
    \frac{(x-l)^2(x-r)^2}{(h_*-V(x))^{5/2}}\dd x
 \ge c\,\frac{\alpha\cdot\alpha^2}{(\alpha^4)^{5/2}}
 =c\alpha^{-7}.
\]
Combining these estimates in \eqref{eq:5.5} yields
\[
 (C_2-kC_1)\partial_\beta T'(h_*)\ge c\alpha^{-7}-C\alpha^{-6},
 \qquad \partial_\beta T'(h_*)\ge c\alpha^{-6}.
\]

\smallskip\noindent\textit{Uniqueness and slope.}
For each sufficiently small $\alpha>0$, Lemma~\ref{lem:5.1}
gives at least one intersection with the vertical line. By
Section~\ref{sec:continuation}, all such intersections lie near
$(0,0)$. At each one, the local minimum of $T'$ increases through
zero as $\beta$ increases. Thus the number of simple critical
periods changes from two to zero by Lemma~\ref{lem:5.2}.

If there were two intersections, the closed segment between them
would lie in $\Delta>0$, where $\Gamma$ is relatively closed.
Transversality makes the intersections isolated, so only finitely
many could lie on this segment. Between consecutive intersections,
local constancy would give zero critical periods from the lower
end and two from the upper end. This contradiction proves uniqueness.

Along the resulting graph, differentiating $T'(h_*,\alpha,\beta(\alpha))=0$
and using $T''(h_*)=0$ gives
\[
 \beta'(\alpha)-k
 =-\frac{\partial_\alpha T'(h_*)+k\partial_\beta T'(h_*)}
           {\partial_\beta T'(h_*)}=O(\alpha).
\]
Since $\alpha k'=\beta'-k$, the derivative $k'$ is bounded.
The mean value theorem gives a finite limit $k_0$ and
$k=k_0+O(\alpha)$, with $k_0>0$ by \eqref{eq:5.7}. Consequently
$\beta=k_0\alpha+O(\alpha^2)$, as asserted.

\subsection{The branch at \texorpdfstring{$(5/2,0)$}{(5/2,0)}}
Here the two turning points approach distinct equilibria of the
limiting system. We shall estimate their contributions to the
period separately. The right turning point determines the scale
of the branch, while the saddle determines the signs of the
parameter derivatives of $T'$.

At energy $h=V(r)$ write $t=r-\alpha$, $e=h_s-h$ and
$d=h_s-V(\alpha)$. Our first goal is to prove that at $h_*$,
\begin{equation}\label{eq:5.9}
 t>-\beta^2,\qquad d=O(\beta^3),\qquad |t|=O(\beta).
\end{equation}

\smallskip\noindent\textit{Location of the right turning point.}
Suppose $t\le-\beta^2$. For $x\le r$ sufficiently close to $5/2$
we then have $\beta^2\le\alpha-x$ and
$(2x-1)(1+\alpha-x)<2x(x-1)$. Hence
\[
 f'(x)\le(\alpha-x)\big((2x-1)(1+\alpha-x)-2x(x-1)\big)<0 .
\]
Since $f>0$ there, $\delta>0$. At the paired points near zero
we have $f<0$ and $f'<0$, so $\delta<0$. The other pairs satisfy
the same strict comparison $\delta(x_+)>\delta(x_-)$ by compactness,
as in the argument at $(0,0)$. Since $x_+(s)<r$ for $s<h_*$,
we obtain $K(s)>0$ on $(0,h_*)$, contrary to $T'(h_*)=0$ by
\eqref{eq:2.2}. This proves $t>-\beta^2$.

\smallskip\noindent\textit{Contributions from the two endpoints.}
Choose small fixed $x_0,\eta>0$ and split the period integral
at $x_0$ and $\alpha-\eta$. The middle part is analytic in
$h,\alpha,\beta$. For the left part, \eqref{eq:saddle} with
$U=h_s-V$ and $a=\alpha^2+\beta^2$ gives
\begin{equation}\label{eq:5.10}
 T_L=-\frac{\log e}{\sqrt a}+O(1),\qquad
 T_L'=\frac1{e\sqrt a}+O(1+|\log e|).
\end{equation}
For the right term let $u=r-x$. Then $h-V(r-u)=\int_0^u f(r-v)\dd v$.
For $|t|<\eta/2$ this gives
\begin{equation}\label{eq:5.11}
\begin{aligned}
 T_R&=\sqrt2\int_0^{\eta+t}\frac{\dd u}{\sqrt{G(u)}},\\
 G(u)&=\int_0^u p(\alpha+t-v)((t-v)^2+\beta^2)\dd v ,
 \qquad p(x)=x(x-1).
\end{aligned}
\end{equation}
The factor $p$ is bounded above and away from zero on this interval.
We write $\asymp$ for two-sided bounds by uniform positive multiples.
Since $t^2-tu+u^2/3$ is positive definite, we have
\[
 G(u)\asymp u(\beta^2+t^2-tu+u^2/3)
       \asymp u\big((\beta+|t|)^2+u^2\big).
\]
Substituting $u=(\beta+|t|)v$ yields
\[
 T_R\asymp(\beta+|t|)^{-1/2}
 \int_0^{(\eta+t)/(\beta+|t|)}
         \frac{\dd v}{\sqrt{v(1+v^2)}} .
\]
As $(t,\beta)\to(0,0)$ the integral tends to a finite positive
limit. Indeed its integrand is $O(v^{-1/2})$ at zero and
$O(v^{-3/2})$ at infinity. Hence
\begin{equation}\label{eq:5.12}
 T_R\asymp(\beta+|t|)^{-1/2}.
\end{equation}

\smallskip\noindent\textit{The scale of the branch.}
We claim that $d\le C\beta^3$. Otherwise, along a sequence in
$\Gamma$ we would have $d/\beta^3\to+\infty$. Compare the periods
at $t=0$ and $t=N\beta$ for a large fixed $N$. In both cases
\[
 d-e=V(\alpha+t)-V(\alpha)
       =\int_0^t p(\alpha+v)(v^2+\beta^2)\dd v
       =O_N(\beta^3).
\]
Thus both energies lie in the annulus with $e\ge\beta^3$ for
sufficiently small $\beta$. By \eqref{eq:5.12}, the ratio of the
right contributions at $N\beta$ and $0$ is at most $C/\sqrt{1+N}$,
where $C$ is independent of $N$. Choose $N$ so that this bound is
less than $1/2$, and then let $\beta\to0$. The right contribution
decreases by at least $c\beta^{-1/2}$, while the middle and left
contributions are $O(1+|\log\beta|)$ by \eqref{eq:5.10}.
Thus $T(V(\alpha+N\beta))<T(V(\alpha))$ even though
$V(\alpha+N\beta)>V(\alpha)$. This contradicts the strict increase
of $T$ on $\Gamma$ and proves the claim.

Return to the double zero. If $-\beta^2<t<0$, the integral
for $d-e$ gives $|d-e|\le C\beta^4$, so $d\ge-C\beta^4$ and
$e=O(\beta^3)$. If $t\ge0$, then $ct^3\le d-e<d$, giving
$t=O(\beta)$ and $0<e\le d=O(\beta^3)$. This completes
\eqref{eq:5.9}. The identity
\[
 d=\frac{\alpha^4(5-2\alpha)}{60}
       -\frac{\alpha^2(2\alpha-3)}6\beta^2
\]
first gives $5/2-\alpha=O(\beta^2)$ since $\alpha$ stays
away from zero. Solving for this difference gives
\[
 5/2-\alpha=\frac{5(2\alpha-3)}{\alpha^2}\beta^2+
             \frac{30d}{\alpha^4}
           =\tfrac85\beta^2+O(\beta^3).
\]

\smallskip\noindent\textit{The parameter derivatives of the period.}
We now estimate $\partial_\alpha T'(h_*)$ and
$\partial_\beta T'(h_*)$. In the endpoint integrals it is
convenient to hold $t$ fixed and let $h=V(\alpha+t)$ vary.
For $\theta=\alpha,\beta$, the chain rule gives
\[
 \left.\partial_\theta T'\right|_t
 =\left.\partial_\theta T'\right|_h+
        T''(h)\left.\partial_\theta h\right|_t .
\]
At $h_*$ the last term vanishes for the \emph{sum} of the three
contributions, since $T''(h_*)=0$. We may therefore work at fixed
$t$ throughout and add the estimates before returning to fixed energy.

Consider first the right contribution. In \eqref{eq:5.11},
$G_\alpha=O(G)$ and $G_t,G_{t\alpha}=O(G/\beta)$, since
$2|t-v|\le ((t-v)^2+\beta^2)/\beta$. In particular,
\[
 \partial_{t\alpha}(G^{-1/2})=
 \frac{3G_tG_\alpha}{4G^{5/2}}
 -\frac{G_{t\alpha}}{2G^{3/2}}
 =O(\beta^{-1}G^{-1/2}).
\]
The same bound holds for $\partial_t(G^{-1/2})$, and all terms
at the upper endpoint are bounded. Thus $\partial_tT_R$ and
$\partial_\alpha\partial_tT_R$ are $O(\beta^{-3/2})$ by
\eqref{eq:5.12}. We have $\partial_t h=p(\alpha+t)(t^2+\beta^2)
\asymp\beta^2$ and $\partial_\alpha\partial_t h=O(\beta^2)$.
Thus $T_R'=(\partial_tT_R)/(\partial_t h)$ and its $\alpha$
derivative at fixed $t$ are both $O(\beta^{-7/2})$.

For the $\beta$ derivative, $G_\beta=O(G/\beta)$ and
$G_{t\beta}=O(G/\beta^2)$ give
$\partial_\beta\partial_t T_R=O(\beta^{-5/2})$ by the same argument.
As $\partial_\beta\partial_t h=O(\beta)$, the quotient rule yields
$\left.\partial_\beta T_R'\right|_t=O(\beta^{-9/2})$.

The leading terms come from the saddle. Differentiating the integral
for $d-e$ at fixed $t$ and using $|t|=O(\beta)$ gives
$\partial_\alpha(d-e)=O(\beta^3)$ and $\partial_\beta(d-e)=O(\beta^2)$.
Differentiating the polynomial for $d$ and then substituting
$\alpha=5/2+O(\beta^2)$ gives
\[
 \partial_\alpha e=-\frac{(5/2)^4}{30}+O(\beta^2)
                  =-\frac{125}{96}+O(\beta^2),\qquad
 \partial_\beta e=-\frac{25}{6}\beta+O(\beta^2).
\]
For either parameter the saddle estimate gives
\[
 \left.\partial_\theta T_L'\right|_t
    =-\frac{\partial_\theta e}{e^2\sqrt a}+O(1/e).
\]
The error follows from $E''=O(1/e)$ and the estimate for
the parameter derivative of $E'$ at fixed $e$ in \eqref{eq:saddle}.

The middle contribution has bounded derivatives. Adding the three
contributions at $h_*$ and multiplying by $e^2$, we obtain
\[
 e^2\partial_\alpha T'(h_*)
  =\frac{125}{96\sqrt a}
    +O(\beta^2+e+e^2\beta^{-7/2})>0.
\]
Similarly, $e=O(\beta^3)$ gives
$e^2\beta^{-9/2}=O(\beta^{3/2})=o(\beta)$, so
\[
 e^2\partial_\beta T'(h_*)=
   \frac{25\beta}{6\sqrt a}
       +O(\beta^2+e+e^2\beta^{-9/2})>0 .
\]
By Lemma~\ref{lem:5.2}, the branch has negative slope and
increasing $\alpha$ across it removes two simple critical periods.

\smallskip\noindent\textit{Uniqueness.}
Fix $\alpha_1<5/2$ close to $5/2$. For sufficiently small
$\beta>0$, Theorems~\ref{thm:1.1} and~\ref{thm:1.2} give two
simple critical periods at $\alpha_1$ and none at $5/2$.
Since $\Delta>0$ throughout this horizontal segment, the change
in the count forces an intersection with $\Gamma$. By
Section~\ref{sec:continuation}, every intersection lies near
$(5/2,0)$. At each one the count changes from two to zero
as $\alpha$ increases. As in Section~\ref{sec:origin}, local
constancy between consecutive intersections excludes a second
crossing.

\subsection{Connection of the branches}
\begin{proof}[Completion of the proof of Theorem~\ref{thm:1.3}]
Cut off the four ends of $\Gamma$ by short transverse segments,
retaining the four cut points. Uniqueness near each end prevents
the remaining set from accumulating at any of the removed endpoints.
By Section~\ref{sec:continuation}, every other limit point belongs
to $\Gamma$. Hence the remaining set is closed and bounded.
Lemma~\ref{lem:5.2} makes it a compact one-dimensional manifold
with four boundary points. Each component is an interval or a circle.
Section~\ref{sec:continuation} excludes circles, and each of the two
disjoint rectangles contains two cut points. Restoring the ends gives
one simple analytic arc in each rectangle, joining $(0,0)$ to $P$
and $Q$ to $(5/2,0)$, respectively.

To count the critical periods in the complementary regions, join
the closures of these arcs by the upper graph of \eqref{eq:1.2}
from $P$ to $Q$. The resulting simple arc and the segment
$[0,5/2]$ on the horizontal axis bound a Jordan domain.
The two remaining portions of $\Delta=0$ run from $P$ and $Q$
to $(1,0)$. Their interiors lie in the domain, since they approach
$(1,0)$ from above and cannot cross the boundary.

Each portion divides the region containing its interior into two.
Since the portions meet only at $(1,0)$, they give three regions
in all. This argument does not require either branch of $\Gamma$
to be a graph. The middle region has $\Delta<0$, as seen at
$\alpha=1$ and small $\beta>0$, and has one simple critical
period by Lemma~\ref{lem:2.4} and Corollary~\ref{cor:3.3}. Each of the other two has
$\Delta>0$ and contains points near the axis with two simple
critical periods by Theorem~\ref{thm:1.1}. Local constancy gives
two throughout each of them. The exterior in the upper half-plane
is connected and contains points with large $\beta$, where $T'>0$.
Thus there are no critical periods in the exterior.
\end{proof}

\appendix
\section{The sign estimate at equal potential values}\label{app:comparison}

To prove Lemma~\ref{lem:3.2} we need $R'(s)>0$ only where $R(s)>0$.
We avoid locating this set by proving a comparison valid at every
energy. At each $s\in(0,h_s)$ we choose a number $\Lambda>0$
such that $R'(s)-\Lambda R(s)\geq0$. The factor $\Lambda$ may
vary with the level. We never differentiate it.

The comparison involves only the restoring force and the two
turning points at the chosen energy. Taking these points as
$-1$ and $1$ gives a linear equation for the position of the
center. Eliminating it leaves three real parameters. The choice
of $\Lambda$ in \eqref{eq:A.4} then leads to two polynomial
inequalities, which we verify by decomposing the polynomials
into nonnegative terms.

\subsection{The comparison in terms of the width}
Recall that $X=x_+-x_-$ and $U(s)=\int_0^s X(t)\dd t$.
To evaluate $U$ at a single level we use
\[
 U(s)=\int_{x_-(s)}^{x_+(s)}(s-V(z))\dd z .
\]
Indeed, the right-hand side vanishes at zero and has derivative
$x_+(s)-x_-(s)=X(s)$, since $s-V(x_\pm(s))=0$ at both endpoints.

Write $W=s-a$. Substituting $K=X'+2sX''$ from \eqref{eq:2.2}
into \eqref{eq:weight} and using $D'=2W$, $W'=1$ and $U'=X$
gives
\begin{align*}
 J&=2sDX''+(D+2sW)X'-(W+s/2)X+3U/4,\\
 J'&=2sDX'''+(3D+6sW)X''+(3W+3s/2)X'-3X/4 .
\end{align*}
Here the primes denote derivatives with respect to $s$.
The identity $4R=2sJ'-J$ and its derivative now yield
\begin{align}
 4R={}&4s^2DX'''+(4sD+12s^2W)X''\notag\\
      &+(3s^2+4sW-D)X'+(W-s)X-3U/4,\label{eq:A.1}\\
 4R'={}&4s^2DX^{(4)}+(12sD+20s^2W)X'''\notag\\
       &+(3D+36sW+15s^2)X''+(3W+9s)X'-3X/4.
       \label{eq:A.2}
\end{align}

\subsection{Normalization at a fixed level}
Fix a regular oval. Write $x_0$ for the midpoint of its turning
points and $\ell$ for half the distance between them. In the
coordinate $x$ defined by writing the original position as
$x_0+\ell x$, the turning points are $-1$ and $1$. The saddle
lies at $-1/r$, where $0<r<1$, and the two nonreal roots give
the quadratic factor
\[
 Q(x)=x^2-2nx+m,\qquad m>n^2.
\]
If the center is at $c$, the restoring force is a positive
multiple of $(1+rx)(x-c)Q(x)$. Since the endpoints have the
same potential value,
\[
 \int_{-1}^1 (1+rx)(x-c)Q(x)\dd x=0.
\]
Thus $c$ is a weighted mean of $x$ on $[-1,1]$. Integration gives
\[
 c=\frac{\displaystyle\int_{-1}^1 x(1+rx)Q(x)\dd x}
      {\displaystyle\int_{-1}^1 (1+rx)Q(x)\dd x}
 =\frac{3r-10n+5rm}{5+15m-10rn}.
\]
Let $E$ and $C$ denote the numerator and denominator of the last
fraction, respectively. Each is $15/2$ times the corresponding
integral. The weight $(1+rx)Q(x)$ is positive on $[-1,1]$,
so $C>0$ and $-C<E<C$. A positive rescaling of energy gives
the restoring force
\begin{equation}\label{eq:A.3}
 q(x)=60(1+rx)(Cx-E)Q(x).
\end{equation}
The factor $60$ ensures that the primitive with zero constant term
has integer coefficients in $r,n,m$. Throughout this appendix
$q$ denotes the rescaled force. The earlier constant $q=f'(1)$
will no longer occur.

\smallskip\noindent\textit{Effect on the energy derivatives.}
Choose $\kappa>0$ so that $\widehat V(x)=V(x_0+\ell x)/\kappa$
satisfies $\widehat V'=q$. The constants $x_0,\ell,\kappa$ are
fixed by the chosen oval and remain fixed as the energy varies.
In particular, the normalized width equals $2$ only at the
chosen level.

Energy $s$ in the new coordinates corresponds to energy
$\kappa s$ in the original ones. The width is divided by $\ell$
and the critical values by $\kappa$, so
\begin{align*}
 \widehat X(s)&=\frac{X(\kappa s)}{\ell},&
 \widehat U(s)&=\frac{U(\kappa s)}{\kappa\ell},\\
 \widehat W(s)&=\frac{W(\kappa s)}{\kappa},&
 \widehat D(s)&=\frac{D(\kappa s)}{\kappa^2}.
\end{align*}
Each term in the expression for $J$ has the same scaling, so
$\widehat J(s)=J(\kappa s)/(\kappa\ell)$.
It follows from $4R=2sJ'-J$ that
\[
 \widehat R(s)=\frac{R(\kappa s)}{\kappa\ell},\qquad
 \widehat R'(s)=\frac{R'(\kappa s)}{\ell}.
\]
Thus the normalization preserves the signs of both $R$ and $R'$.
We work in the new coordinates and omit the hats.

\smallskip\noindent\textit{Evaluation at the chosen level.}
Let $V_0(x)=\int_0^x q(z)\dd z$. Since the center is at $E/C$,
we have $V(x)=V_0(x)-V_0(E/C)$ and $s=V_0(1)-V_0(E/C)$.
To evaluate $W$ and $D$, divide $V_0$ by $Q$ and write the
remainder as $a_0+a_1x$. At the root $n+i\sqrt{m-n^2}$ of $Q$,
the values of $V_0$ and its remainder agree. Taking real and
imaginary parts gives
\[
 W=V_0(1)-a_0-na_1,\qquad D=W^2+(m-n^2)a_1^2 .
\]
The constant $V_0(E/C)$ cancels from $W$ because it occurs in
both the energy and the real part of the critical value.
For $U$, integration by parts gives
\[
 U=\big[x(s-V(x))\big]_{-1}^{1}+\int_{-1}^1 xq(x)\dd x
   =\int_{-1}^1 xq(x)\dd x .
\]
To evaluate the derivatives of $X$, first differentiate
$V(x_\pm(s))=s$ along the two branches. We obtain
\[
 q(x_\pm)x_\pm'=1,\qquad
 q(x_\pm)x_\pm''+q'(x_\pm)(x_\pm')^2=0.
\]
Primes on $q$ denote derivatives with respect to $x$.
Differentiating twice more, then evaluating at $x_\pm=\pm1$
and subtracting the two branch values, gives
\begin{align*}
 X'&=\left[\frac1q\right]_{-1}^1,\qquad
 X''=\left[-\frac{q'}{q^3}\right]_{-1}^1,\qquad
 X'''=\left[\frac{3(q')^2-qq''}{q^5}\right]_{-1}^1,\\
 X^{(4)}&=\left[\frac{-15(q')^3+10qq'q''-q^2q'''}{q^7}\right]_{-1}^1 .
\end{align*}

\subsection{Choice of the comparison factor}
Where $R<0$, a larger $\Lambda$ makes $R'-\Lambda R\geq0$
easier to satisfy. Where $R>0$, the reverse holds. We choose
$\Lambda$ using the rates at which the turning points move
and their distances from the saddle and the two nonreal roots.

Write $q_\pm=q(\pm1)$ and $Q_\pm=Q(\pm1)$. At the chosen level
$x_+'=1/q_+>0$ and $x_-'=1/q_-<0$. Define the positive speeds
\[
 u=\frac1{q_+},\qquad v=-\frac1{q_-}
\]
and the weighted sums
\[
 L=\frac{u}{Q_+}+\frac{v}{Q_-},\qquad
 Y=r\left(\frac{v}{1-r}-\frac{u}{1+r}\right).
\]
Then $X'=u+v$. Let $i=0$ for $0<m\leq1$ and $i=1$ for $m\geq1$.
Either choice gives the same value of $i(m-1)L$ at $m=1$.
We claim that
\begin{equation}\label{eq:A.4}
 R'-\Lambda R\geq0,\qquad
 \Lambda=\frac{4X'}{1+m}+\frac32\big(Y+i(m-1)L\big).
\end{equation}

\smallskip\noindent\textit{The terms involving the roots.}
The quantity $Y$ measures the change in the product of the
distances from the turning points to the saddle. Indeed,
$x_+'=u$ and $x_-'=-v$ give
\[
 Y=-\frac{\mathrm d}{\mathrm ds}
      \log\big((1+rx_+)(1+rx_-)\big)
\]
at the chosen level. Likewise, $Q_\pm$ are the squared distances
from the turning points to either nonreal root. Each speed
in $L$ is weighted by the reciprocal of the corresponding
squared distance. Using $2(1\mp n)=Q_\pm-(m-1)$, we obtain
\[
 \frac{\mathrm d}{\mathrm ds}\log\big(Q(x_+)Q(x_-)\big)
 =\frac{2(1-n)u}{Q_+}+\frac{2(1+n)v}{Q_-}
 =X'-(m-1)L .
\]
This explains the division at $m=1$. Since $L>0$, the
logarithmic derivative falls below $X'$ precisely when $m>1$.
The term $i(m-1)L$ retains the difference only in this case.

The coefficient $3/2$ comes from the behavior at the center.
By Lemmas~\ref{lem:2.1} and~\ref{lem:3.1}, both $X/\sqrt{s}$
and $R/s^{3/2}$ are analytic at zero, and $X/\sqrt{s}$ has a
positive limit there. Hence $R/X^3$ is analytic at zero.
Evaluating its derivative at the chosen level, where $X=2$, gives
\[
 X^3(R/X^3)'=R'-\tfrac32X'R .
\]
For $m\geq1$ the preceding identities give
\[
 Y+(m-1)L
 = X'-\frac{\mathrm d}{\mathrm ds}
 \log\big((1+rx_+)(1+rx_-)Q(x_+)Q(x_-)\big).
\]
This identity suggests the term $\tfrac32(Y+i(m-1)L)$ in
\eqref{eq:A.4}. The other term is proportional to $X'/(1+m)$,
where $1+m=(Q_++Q_-)/2$ is the mean of the squared distances
to either nonreal root.

\smallskip\noindent\textit{The coefficient of $X'/(1+m)$.}
A symmetric limiting case gives a lower bound on this coefficient.
Take $n=0$, $m=1$ and let $r$ tend to zero in \eqref{eq:A.3}.
Then $C=20$ and $E=0$ in the limit, so the force becomes
$1200x(1+x^2)$. We may divide it by $1200$. Indeed, dividing
the energy by $\kappa$ multiplies $X',Y,L$ by $\kappa$, divides
$R$ by $\kappa$ and leaves $R'$ unchanged. The comparison is
therefore invariant under this rescaling.

For $q(x)=x(1+x^2)$ the potential is $V(x)=x^2/2+x^4/4$.
Solving $V(x)=s$ gives $X(s)=2\sqrt{\sqrt{1+4s}-1}$. At the
level through $\pm1$ we have
\[
 s=\tfrac34,\quad W=D=1,\quad U=\tfrac{16}{15},\quad
 X'=1,\quad X''=-1,\quad X'''=\tfrac94,\quad X^{(4)}=-\tfrac{63}{8}.
\]
By \eqref{eq:A.1} and \eqref{eq:A.2}, $R=-13/40$ and
$R'=-75/128$. Since $Y=0$ and $m-1=0$, replacing $4$ in
\eqref{eq:A.4} by a coefficient $b_0$ would require
\[
 -\frac{75}{128}+\frac{13b_0}{80}\geq0,
 \qquad\text{or equivalently}\qquad b_0\geq\frac{375}{104}.
\]
Although the degree drops at $r=0$, the turning points remain
simple. All quantities in the comparison are continuous at this
limit, so the bound is necessary. The smallest integer satisfying
it is $4$.

\smallskip\noindent\textit{Positivity of $\Lambda$.}
Since $r/(1+r)<1/2$, we have $Y>-u/2>-X'/2$. Also
$Q_\pm\leq1+m+2\sqrt m\leq2(1+m)$ gives $L\geq X'/(2(1+m))$.
Using both $i(m-1)\geq0$ and $i(m-1)\geq m-1$, we conclude that
\[
 \Lambda>
 \left(\frac4{1+m}-\frac34+\frac{3(m-1)}{4(1+m)}\right)X'
 =\frac{5X'}{2(1+m)}>0.
\]
It remains to establish the inequality in \eqref{eq:A.4}.

\subsection{Reduction to two polynomial inequalities}
For each $i$ we clear the denominators in \eqref{eq:A.4}
by a positive factor. Let $G=-q_+q_->0$ and define
\[
 N_i=32(1+m)C^8G^7(R'-\Lambda R).
\]
We first check that $N_i$ is a polynomial in $r,n,m$ with
integer coefficients. Write $V_0(x)=\sum_{j=1}^5 F_jx^j$.
Since $F_5=12rC$ and $s=V_0(1)-V_0(E/C)$, we have
\[
 C^4s=C^4V_0(1)-\sum_{j=1}^4F_jE^jC^{4-j}-12rE^5.
\]
Thus $C^8$ clears the denominators in $s^2$. For $1\leq j\leq4$,
the factor $G^{2j-1}$ clears those in $X^{(j)}$. The formulas
for $W$ and $D$ have integer coefficients because $Q$ is monic.
Only the even powers in $xq(x)$ contribute to $U$, giving
\[
 U=40\big(2nE+(C-rE)m\big)+24(C-rE-2nrC).
\]
By \eqref{eq:A.1} and \eqref{eq:A.2}, both $16C^8G^5 R$ and
$16C^8G^7 R'$ are therefore polynomials with integer coefficients.
The same holds for $G^2X'$, $G^2Y$ and $G^2L$, since
$q_\pm=60(1\pm r)(\pm C-E)Q_\pm$. In these terms the expression
for $N_i$ used by the program is
\[
\begin{aligned}
 N_i={}&2(1+m)(16C^8G^7R')\\
 &-\big[8G^2X'+3(1+m)(G^2Y+i(m-1)G^2L)\big](16C^8G^5R).
\end{aligned}
\]

To reduce the degrees, we remove common factors that are
strictly positive throughout the domain. We divide $N_i$ by
$Q_+Q_-$ four times and then by each of $C+E$ and $C-E$ six
times. At each step the program checks that the remainder is zero
and that multiplying the quotient by the divisor recovers the
dividend. Let $P_i$ be the final quotient divided by the positive
greatest common divisor of its coefficients. Thus $P_i$ has the
sign of $R'-\Lambda R$.

Both $P_0$ and $P_1$ have degrees $24,20,20$ in $r,n,m$,
respectively. Every monomial $r^jn^km^\ell$ in either expansion
also satisfies $k+2\ell\leq40$. These bounds determine the
powers needed in the following substitutions.

\subsection{Reduction to nonnegative variables}
We prove $P_0\geq0$ for $m\leq1$ and $P_1\geq0$ for $m\geq1$.
We first assume $n\ne0$ and take $\varepsilon=1$ for $n>0$ and
$\varepsilon=-1$ for $n<0$. The case $n=0$ will follow by
continuity.

In all three regions below we set $r=1/(1+x)$. In each row
we substitute the indicated values of $(n,m)$ into $P_i$,
then multiply by $(1+x)^{24}$ and by the factor in the last
column. Both factors are positive. We denote the resulting
polynomial in each region by $F(x,y,z)$.
\begin{center}
\small
\begin{tabular}{@{}clcll@{}}
\toprule
Region & Range & $i$ & $(n,m)$ & Additional factor\\
\midrule
$\mathrm L$ & $m\leq1$ & $0$ &
$\big(\frac{\varepsilon}{(1+y)(1+z)},\frac1{(1+y)^2}\big)$ &
$(1+y)^{40}(1+z)^{20}$\\[3pt]
$\mathrm M$ & $m\geq1,\ |n|\leq1$ & $1$ &
$\big(\frac{\varepsilon}{1+y},1+z\big)$ & $(1+y)^{20}$\\[3pt]
$\mathrm H$ & $|n|\geq1$ & $1$ &
$\big(\varepsilon(1+y),(1+y)^2+z\big)$ & $1$\\
\bottomrule
\end{tabular}
\end{center}
To check coverage, take $x=1/r-1$ and, in the order of the rows,
choose $(y,z)$ to be
\[
 \left(\frac1{\sqrt m}-1,\frac{\sqrt m}{|n|}-1\right),\qquad
 \left(\frac1{|n|}-1,m-1\right),\qquad
 \left(|n|-1,m-n^2\right),
\]
respectively. Each admissible triple with $n\ne0$ belongs to at
least one row and yields $x>0$, $y,z\geq0$. In region $\mathrm L$,
for instance, the monomial $r^jn^km^\ell$ becomes
\[
 \varepsilon^k(1+x)^{24-j}(1+y)^{40-k-2\ell}(1+z)^{20-k}.
\]
The degree bounds ensure that all these exponents are nonnegative.
In region $\mathrm M$ the only additional denominator is a power
of $1+y$ of degree at most $20$. Region $\mathrm H$ introduces
no further denominators.

\smallskip\noindent\textit{Subdivision of region $\mathrm H$.}
The trinomial argument below applies directly in $\mathrm L$
and $\mathrm M$. In $\mathrm H$ we first split the domain at
$x=y$. For $x\geq y$ we use the difference $x-y$ as the new $x$,
and for $x\leq y$ we use $y-x$ as the new $y$. It therefore
suffices to check $F(x+y,y,z)$ and $F(x,x+y,z)$, respectively,
on the nonnegative octant.

Only $F(x,x+y,z)$ with $\varepsilon=1$ requires a further
subdivision. In this case $Q_+=(x+y)^2+z$ and $1-r=x/(1+x)$
vanish simultaneously at the origin. The substitutions $x=\xi y$
and $z=\eta y^2$ give $Q_+=y^2((1+\xi)^2+\eta)$ and transform
each monomial $x^ay^bz^c$ into $\xi^a\eta^c y^d$, where
$d=a+b+2c$. This suggests grouping terms by $d$.

We verify the sum of the terms with $d>18$ in the original
variables of $F(x,x+y,z)$. In the remaining sum
$F_0=\sum f_{abc}x^ay^bz^c$ the expansion gives $8\leq d\leq18$.
We show that this second sum is also nonnegative by rescaling
$y$ and considering two ranges of a single variable $w$. Set
\[
 x=\xi y,\qquad z=\eta y^2,\qquad y=\frac{2\xi^2w}{1+2\eta}.
\]
For positive $x,y,z$ these substitutions are inverted by
$\xi=x/y$, $\eta=z/y^2$ and $w=y(1+2\eta)/(2\xi^2)$.
Since $8\leq d\leq18$, we can remove the common eighth power
of $2\xi^2w$ and clear denominators without changing the sign.
The resulting polynomial is
\begin{align*}
 \Phi(\xi,w,\eta)
 &=\frac{(1+2\eta)^{18}}{(2\xi^2w)^8}F_0(\xi y,y,\eta y^2)\\
 &=\sum_{a,b,c}f_{abc}\,\xi^a\eta^c
   (2\xi^2w)^{d-8}(1+2\eta)^{18-d}.
\end{align*}
The exponent of $w$ is $d-8$, at most $10$. To cover $w\geq1$
and $0<w\leq1$, respectively, it therefore suffices to check
\[
 \Phi(\xi,1+t,\eta),\qquad
 (1+t)^{10}\Phi\big(\xi,1/(1+t),\eta\big)
\]
for nonnegative $\xi,t,\eta$. The factor $(1+t)^{10}$ in the
second expression is positive. Once the two inequalities are
proved for positive $x,y,z$, continuity of $F_0$ gives the
same conclusion when a coordinate is zero.

\subsection{Verification by nonnegative trinomials}
The substitutions leave ten polynomials to check. We show that
each is a sum of nonnegative trinomials and a polynomial with
nonnegative coefficients.

Write $\boldsymbol t^p=t_1^{p_1}t_2^{p_2}t_3^{p_3}$ for a monomial
with nonnegative integer exponents. A negative term at $h$ can
be paired with two positive terms whose exponents have midpoint
$h$. Indeed, if $p+q=2h$ and $a,b,c$ are positive integers with
$4ac\geq b^2$, then for $t_1,t_2,t_3\geq0$ the arithmetic--geometric
mean inequality gives
\[
 a\boldsymbol t^p-b\boldsymbol t^h+c\boldsymbol t^q
 \geq (2\sqrt{ac}-b)\boldsymbol t^h\geq0.
\]
For example, three terms in region $\mathrm M$ with $\varepsilon=1$,
after division by their common positive factor, give
\[
 1585x^4z^4-4x^2z^5+84z^6
 =z^4\big((2x^2-z)^2+1581x^4+83z^2\big).
\]
Completing the square here uses only part of each positive
coefficient. The unused portions remain available to compensate
for other negative terms.

Table~\ref{tab:coeff} lists the number of nonzero terms before
subtraction and the number of trinomials used. Regions $\mathrm L$
and $\mathrm M$ contribute four polynomials. In $\mathrm H$ we
have two for $\varepsilon=-1$ and one for $\varepsilon=1$,
$x\geq y$. The last three rows correspond to the remaining case,
one for $d>18$ and two for $d\leq18$.

\begin{table}[!htbp]
\centering
\caption{Decompositions of the transformed polynomials.
The inequalities between $x$ and $y$ refer to the variables
before the subdivision of region $\mathrm H$.}\label{tab:coeff}
\small
\begin{tabular}{@{}cclrr@{}}
\toprule
Region & $\varepsilon$ & Conditions & Terms & Trinomials\\
\midrule
$\mathrm L$ & $-1$ & & $21\,472$ & $6$\\
$\mathrm L$ & $+1$ & & $21\,349$ & $0$\\
$\mathrm M$ & $-1$ & & $10\,566$ & $0$\\
$\mathrm M$ & $+1$ & & $10\,503$ & $2$\\
$\mathrm H$ & $-1$ & $x\geq y$ & $13\,122$ & $1$\\
$\mathrm H$ & $-1$ & $x\leq y$ & $13\,413$ & $22$\\
$\mathrm H$ & $+1$ & $x\geq y$ & $13\,059$ & $66$\\
$\mathrm H$ & $+1$ & $x\leq y,\ d>18$ & $12\,732$ & $108$\\
$\mathrm H$ & $+1$ & $x\leq y,\ d\leq18,\ w\geq1$ & $2\,119$ & $176$\\
$\mathrm H$ & $+1$ & $x\leq y,\ d\leq18,\ 0<w\leq1$ & $1\,666$ & $53$\\
\midrule
\multicolumn{3}{@{}l}{Total} & $120\,001$ & $434$\\
\bottomrule
\end{tabular}
\end{table}

\smallskip\noindent\textit{Construction and verification.}
The standalone program \texttt{lemma32.py} constructs the
polynomials from \eqref{eq:A.3} using exact integer and rational
arithmetic. For each negative coefficient at $h$, it searches
for a pair of positive coefficients at $p=h+\delta$ and
$q=h-\delta$ with $|\delta_1|,|\delta_2|\leq4$ and $|\delta_3|\leq2$.
Among the available pairs it selects one with the largest product
and records the portions used.

A separate routine starts from the original coefficients of each
transformed polynomial. For every recorded trinomial it verifies
$p+q=2h$, $a,b,c>0$ and $4ac\geq b^2$. It subtracts the
trinomials and checks that every remaining coefficient is
nonnegative. This last check ensures that if several trinomials
share a positive coefficient, the sum of the portions used never
exceeds that coefficient. Running the program with the
\texttt{-{}-show} option prints all $434$ trinomials.

\smallskip\noindent\textit{Conclusion of the proof of Lemma~\ref{lem:3.2}.}
Reversing the substitutions and cancelling the positive factors
gives $P_0\geq0$ for $m\leq1$ and $P_1\geq0$ for $m\geq1$ when
$n\ne0$. For fixed $r,m$ both inequalities extend to $n=0$ by
continuity on their respective domains. Thus \eqref{eq:A.4}
holds at every admissible level. Whenever $R>0$, we now have
$R'\geq\Lambda R>0$. The normalization preserves both signs,
which completes the proof.\hfill$\square$

\clearpage

\noindent\textbf{Data Availability.} No datasets were generated or analysed during the current study.

\noindent\textbf{Conflicts of Interest.} The authors declare that they have no conflicts of interests regarding the publication of this paper.

\noindent\textbf{Declaration on the Use of AI.} ChatGPT 6.3 (Astra) was used to explore and refine parts of the proofs, check intermediate calculations and identify possible gaps in the arguments. The authors checked all mathematical arguments and take responsibility for the mathematical claims and their presentation.



\begin{thebibliography}{99}

\bibitem{Cen2021}
X. Cen,
New lower bound for the number of critical periods for planar
polynomial systems,
\emph{J. Differential Equations} \textbf{271} (2021), 480--498.

\bibitem{Chicone1987}
C. Chicone,
The monotonicity of the period function for planar Hamiltonian
vector fields,
\emph{J. Differential Equations} \textbf{69} (1987), 310--321.

\bibitem{ChiconeJacobs1989}
C. Chicone and M. Jacobs,
Bifurcation of critical periods for plane vector fields,
\emph{Trans. Amer. Math. Soc.} \textbf{312} (1989), 433--486.

\bibitem{ChowSanders1986}
S.-N. Chow and J.~A. Sanders,
On the number of critical points of the period,
\emph{J. Differential Equations} \textbf{64} (1986), 51--66.

\bibitem{ChowWang1986}
S.-N. Chow and D. Wang,
On the monotonicity of the period function of some second order equations,
\emph{\v{C}asopis P\v{e}st. Mat.} \textbf{111} (1986), 14--25.

\bibitem{CGS2008}
A. Cima, A. Gasull and P.~R. da Silva,
On the number of critical periods for planar polynomial systems,
\emph{Nonlinear Anal.} \textbf{69} (2008), 1889--1903.

\bibitem{GV2014}
A. Garijo and J. Villadelprat,
Algebraic and analytical tools for the study of the period function,
\emph{J. Differential Equations} \textbf{257} (2014), 2464--2484.

\bibitem{GI2004}
L. Gavrilov and I.~D. Iliev,
Complete hyperelliptic integrals of the first kind and their non-oscillation,
\emph{Trans. Amer. Math. Soc.} \textbf{356} (2004), 1185--1207.

\bibitem{GMV2011}
M. Grau, F. Ma\~nosas and J. Villadelprat,
A Chebyshev criterion for Abelian integrals,
\emph{Trans. Amer. Math. Soc.} \textbf{363} (2011), 109--129.

\bibitem{Li2023}
C. Li,
Study of period functions,
\emph{Math. Theory Appl.} \textbf{43} (2023), no.~1, 1--31.

\bibitem{LiLu2008}
C. Li and K. Lu,
The period function of hyperelliptic Hamiltonians of degree~5
with real critical points,
\emph{Nonlinearity} \textbf{21} (2008), 465--483.

\bibitem{LLT2026}
C. Liu, H. Liu and R. Tian,
Period functions of quasilinear equations involving the $p$-Laplace operator,
preprint (2026), 

\bibitem{LX2020}
C. Liu and D. Xiao,
The smallest upper bound on the number of zeros of Abelian integrals,
\emph{J. Differential Equations} \textbf{269} (2020), 3816--3852.

\bibitem{MRV2017}
F. Ma\~nosas, D. Rojas and J. Villadelprat,
Study of the period function of a two-parameter family of centers,
\emph{J. Math. Anal. Appl.} \textbf{452} (2017), 188--208.

\bibitem{MV2009}
F. Ma\~nosas and J. Villadelprat,
Criteria to bound the number of critical periods,
\emph{J. Differential Equations} \textbf{246} (2009), 2415--2433.

\bibitem{Schaaf1985}
R. Schaaf,
A class of Hamiltonian systems with increasing periods,
\emph{J. Reine Angew. Math.} \textbf{363} (1985), 96--109.

\bibitem{VZ2020}
J. Villadelprat and X. Zhang,
The period function of Hamiltonian systems with separable variables,
\emph{J. Dynam. Differential Equations} \textbf{32} (2020), 741--767.

\bibitem{Wang2022}
J. Wang,
Monotonicity and critical points of the period function for potential system,
preprint (2022),

\bibitem{YangZeng2009}
L. Yang and X. Zeng,
The period function of potential systems of polynomials with real zeros,
\emph{Bull. Sci. Math.} \textbf{133} (2009), 555--577.

\end{thebibliography}
\end{document}